\documentclass[11pt]{amsart}
\usepackage[utf8]{inputenc}
\usepackage[T1]{fontenc}
\usepackage{lmodern}
\usepackage{amsmath,amssymb,amsthm}
\usepackage[margin=1.15in]{geometry}
\usepackage{enumitem}
\usepackage[colorlinks=true,linkcolor=blue,citecolor=blue,urlcolor=blue]{hyperref}
\usepackage{overpic}
\usepackage{xcolor}
\usepackage[dvipsnames]{xcolor}

\newtheorem{theorem}{Theorem}

\newtheorem{corollary}[theorem]{Corollary}
\newtheorem{thm}{Theorem}[section]
\newtheorem{proposition}[thm]{Proposition}
\newtheorem{lemma}[thm]{Lemma}

\newtheorem{cl}[thm]{Claim}
\theoremstyle{definition}
\newtheorem{definition}[thm]{Definition}

\newtheorem{remark}[thm]{Remark}

\numberwithin{equation}{section}

\newcommand{\Leb}{\operatorname{Leb}}
\newcommand{\var}{\operatorname{var}}
\newcommand{\dist}{\operatorname{dist}}
\newcommand{\sgn}{\operatorname{sgn}}
\newcommand{\cL}{\mathcal L}
\newcommand{\cJ}{\mathcal J}
\newcommand{\cK}{\mathcal K}
\newcommand{\cT}{\mathcal T}

\newcommand{\fD}{\mathfrak D}
\newcommand{\bI}{U_h}
\newcommand{\R}{\mathbb R}

\newcommand{\eps}{\varepsilon}
\newcommand{\eqdef}{\mathrel{\stackrel{\mathrm{def}}{=}}}

\title[A law of the iterated logarithm for SRB averages]{A law of the iterated logarithm for the modulus of continuity of SRB averages in transversal families of piecewise expanding unimodal maps}

\author[F. Contreras and S. A. P\'erez ]{Fabi\'an Contreras and Sebasti\'an A. P\'erez}
\address{Departamento de Matem\'atica, Universidad T\'ecnica Federico Santa Mar\'ia, Valpara\'iso, Chile}
\email{fabian.contrerasb@usm.cl}
\email{sebastian.perezo@usm.cl}


\begin{document}

\begin{abstract}
Let $f_t\colon[0,1]\to[0,1]$, $t\in[a,b]$, be a $C^{2,1}$ (for instance $C^3$) family of
topologically mixing piecewise expanding unimodal maps with a common
turning point $c$, let $\mu_t=\rho_t\,dx$ be the absolutely continuous
invariant (SRB) measure of $f_t$, and let $\varphi$ be a H\"older observable. It is
known that the response $\Gamma(t)=\int\varphi\,d\mu_t$ is, in general,
not differentiable: linear response holds only along the topological
class of $f_t$, and fails as soon as the family is transversal to it, i.e., when $J_t(c)=\sum_{k\geqslant0}v_t(f_t^k(c))/Df_t^k(f_t(c))\ne0$,
where $v_t=\partial_sf_s|_{s=t}$. We determine the exact size of this
failure. For Lebesgue almost every $t$ with $J_t(c)\ne0$ and
$\sigma_t(\varphi)>0$,
\[
  \limsup_{h\downarrow0}\frac{\Gamma(t+h)-\Gamma(t)}
  {h\sqrt{|\log h|\,\log\log|\log h|}}
  =
   \frac{\sqrt2\,\rho_t(c)\,\fD_t \,|J_t(c)|\,\sigma_t(\varphi)}{\sqrt{\chi_t}},
\]
where  $\fD_t$ is the sum of the reciprocals of the absolute values of the one-sided derivatives of $f_t$ at $c$, $\sigma_t(\varphi)$ is the diffusion coefficient of $\varphi$, and
$\chi_t$ is the Lyapunov exponent of $\mu_t$. The $\liminf$ is the negative of this
constant, and in fact the rescaled increments of $\Gamma$ at the scales
$h^u$, $u\in(0,1]$, satisfy Strassen's functional law of the iterated
logarithm. These results are the almost sure counterparts of the
central limit theorem of De Lima and Smania for the same quantity, and
the constant above is exactly $\sqrt2$ times their limiting standard
deviation.
\end{abstract}


\maketitle

\section{Introduction}

The statistical properties of a chaotic system are described by its
SRB measure, and the way this measure depends on the parameters of the
system is a basic issue in nonequilibrium statistical mechanics and in
averaging theory \cite{Ru99,Do05,CD09}. For a dynamical system $f$ with
an SRB measure $\mu$, the time average of an observable $\varphi$ along a typical orbit,
\begin{equation}\label{eq:birkhoff}
  \frac1N\sum_{n=0}^{N-1}\varphi(f^nx)\longrightarrow\int\varphi\,d\mu ,
\end{equation}
is the quantity that is measured in an experiment or a simulation. When
the system depends on a parameter $t$, with SRB measure $\mu_t$, the
\emph{response}
\[
  \Gamma(t)=\int\varphi\,d\mu_t
\]
describes how this measured quantity changes with $t$, and its
derivative $\Gamma'(t)$, when it exists, is the \emph{susceptibility}
of the system. For smooth uniformly hyperbolic systems, Ruelle
showed that $\Gamma$ is differentiable and gave a formula for
$\Gamma'(t)$, the linear response formula \cite{Ru97,Ru09}. He also asked
what happens in the presence of singularities, and proposed piecewise
expanding unimodal maps as the simplest test case \cite{Ru05}.

A \emph{piecewise expanding unimodal map} is a map
$f\colon[0,1]\to[0,1]$ for which there are a point $c\in(0,1)$ and two
$C^2$ maps $f_L$, defined on $[0,c+\eps]$, and $f_R$, defined on
$[c-\eps,1]$, with $f_L(c)=f_R(c)$, $Df_L>0>Df_R$ and
$|Df_*|\geqslant\lambda>1$ for $*=L,R$, such that $f=f_L$ on $[0,c]$ and
$f=f_R$ on $[c,1]$. Such a map has an absolutely continuous invariant
probability measure $\mu=\rho\,dx$ \cite{LY73}. If $f$ is topologically
mixing on its dynamical interval $[f^2(c),f(c)]$, then $\mu$ is unique
\cite{Bo77} and exponentially mixing \cite{Ba00}, and it is the SRB
measure of $f$: \eqref{eq:birkhoff} holds for Lebesgue almost every $x$
and every continuous $\varphi$. The density $\rho$ is not smooth: it
has jumps at the points $c_k=f^k(c)$, $k\geqslant1$, of the
postcritical orbit, whose sizes decay exponentially in $k$. These
jumps are the source of all the phenomena studied in this paper.

For this class the answer to Ruelle's question turned out to be subtle.
Baladi \cite{Ba07} found a family of tent maps for which $\Gamma$ is not
Lipschitz at a given parameter (see also \cite{Ma07}), and Baladi and
Smania \cite{BS08,BS09} showed that, for a smooth one-parameter family
$f_t$ with a common turning point $c$, $\Gamma$ is differentiable, with
derivative given by Ruelle's formula, if and only if the family is
tangent to the topological class of $f_t$, that is, if and only if
\begin{equation}\label{eq:J}
  J_t(c)=\sum_{k=0}^{\infty}\frac{v_t(f_t^k(c))}{Df_t^k(f_t(c))}=0,
  \qquad v_t=\partial_sf_s\big|_{s=t}.
\end{equation}
The coefficient $J_t(c)$ has a transparent meaning. Writing
$c_n(t)=f_t^n(c)$ and differentiating $c_{n+1}(t)=f_t(c_n(t))$ gives
\begin{equation}\label{eq:intro-deriv}
  \partial_tc_n(t)=Df_t^{n-1}(c_1(t))\,J_t^{(n)}(c),\qquad
  J_t^{(n)}(c)=\sum_{k=0}^{n-1}\frac{v_t(c_k(t))}{Df_t^k(c_1(t))},
\end{equation}
so that $J_t(c)=\lim_{n\to\infty}\partial_tc_n(t)/Df_t^{n-1}(c_1(t))$.

\begin{figure}[h]
\begin{overpic}[scale=.6,
]{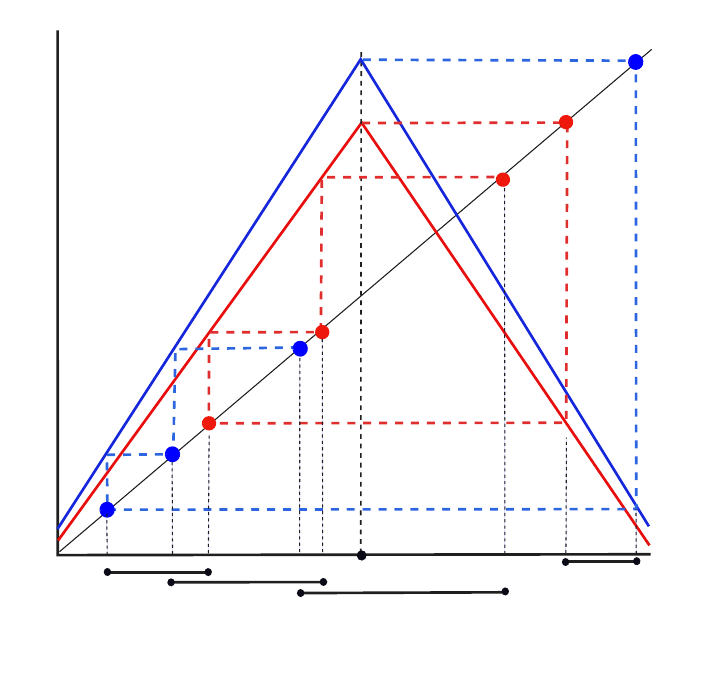}
	        \put(93,88){$c_1(t+h)$}
	             \put(83,78){$c_1(t)$}
	               \put(43,42){$c_4(t+h)$}
	                        \put(73,67){$c_4(t)$}
		\put(30,84){\Large \textcolor{blue}{$f_{t+h}$}}	
			\put(25,66){\Large \textcolor{red}{$f_{t}$}}	
			   \put(49.8,15){$c$}
                 \end{overpic}
		\vspace{-.7cm}
		\caption{The iterates $c_k(t)$
and $c_k(t + h)$ lie on the same side of $c$ for $k<4$, but $c_4(t)$ and $c_4(t + h)$ lie
on opposite sides: the kneading sequences of $f_t$ and $f_{t+h}$ differ.}
		\label{fig:tienda}
\end{figure}

If $J_t(c)=0$, the postcritical orbit moves with the parameter at a
bounded speed. If $J_t(c)\neq0$, the family is called
\emph{transversal}: to first order, changing $t$ into $t+h$ has the
same effect on the postcritical orbit as moving the critical value
from $c_1$ to $c_1+J_t(c)\,h$. Thus $J_t(c)$ is the speed of the
critical value relative to the point of $f_{t+h}$ that keeps the
itinerary of $c_1(t)$, and this displacement is amplified by the
dynamics: for every sufficiently small $h\neq0$, of either sign, some
iterate $c_n(t+h)$, with $n=O(\log(1/|h|))$, lands on the opposite
side of $c$ from $c_n(t)$. Hence the kneading sequences of $f_{t+h}$
and $f_t$ differ, and the two maps are not topologically conjugate
(Figure~\ref{fig:tienda}). The converse does not hold: $J_t(c)=0$
only says that the family is tangent to the topological class of
$f_t$, see~\cite{BS08,BS09}.

Transversality is the generic situation, and it is the
condition used in the study of typical behaviour in parameter space
\cite{Ts00,Sch11,Sch15,BBS15}; for the family of tent maps it holds at
almost every parameter (Corollary~\ref{cor:tent}). Thus, for typical
families, the susceptibility does not exist, and linear response
fails. We refer to Baladi's survey \cite{Ba14} for a broader
discussion of linear response and its failure.

Once differentiability fails, the natural question is \emph{how} it
fails, i.e., which quantitative law replaces the susceptibility. A first,
crude answer is that $|\Gamma(t+h)-\Gamma(t)|=O(h|\log h|)$ (see
\eqref{eq:apriori} below, which follows from Keller's estimate
$\|\rho_{t+h}-\rho_t\|_{L^1}=O(h|\log h|)$ \cite{Ke82}, see also
\cite[\S4.1]{Ba14}). De Lima and Smania \cite{DS18} found the typical
size of the increments. For a transversal $C^2$ family of mixing $C^4$
maps and a Lipschitz observable with $\sigma_t(\varphi)\ne0$ for every
$t\in[a,b]$, they proved a \emph{central limit theorem in the
parameter}: if $t$ is chosen at random, uniformly in $[a,b]$, then
\begin{equation}\label{eq:DS}
  \frac{\Gamma(t+h)-\Gamma(t)}{\Psi_t\,h\sqrt{|\log h|}}
  \xrightarrow[h\to0]{\ \text{law}\ }
  \mathcal N(0,1),
  \qquad
  \Psi_t=\frac{\sigma_t(\varphi)\,S_t\,J_t(c)}{\sqrt{\chi_t}},
\end{equation}
where $\sigma_t(\varphi)$ is the diffusion coefficient of $\varphi$ with
respect to $(f_t,\mu_t)$, $S_t=\rho_t(c_1(t)^-)-\rho_t(c_1(t)^+)$ is the
size of the jump of $\rho_t$ at the turning value $c_1(t)$, and
$\chi_t=\int\log|Df_t|\,d\mu_t$ is the Lyapunov exponent. Thus
increments of size $h\sqrt{|\log h|}$, with Gaussian fluctuations, are
what one observes when sampling the response at random parameters.

The central limit theorem \eqref{eq:DS} is a statement about the
distribution of the increments as $t$ ranges over $[a,b]$. It says
nothing about the increments at a \emph{fixed} parameter, which is the
situation of an experimentalist who tunes the parameter around a given
value. This is the question we answer here. We show that, at almost
every transversal parameter, the increments obey the \emph{law of the
iterated logarithm}: their envelope is exactly
\[
  \sqrt2\,|\Psi_t|\;h\sqrt{|\log h|\,\log\log|\log h|},
\]
and, more precisely, the rescaled increments over the scales $h^u$,
$0<u\leqslant1$, satisfy Strassen's functional law of the iterated
logarithm (Theorems~\ref{thm:A} and~\ref{thm:B}). In particular,
$\Gamma$ is not Lipschitz at almost every transversal parameter, its
exact modulus of continuity is known there, and the constant involves
only quantities of the unperturbed system $f_t$ that can be estimated
from its time series: the invariant density at the turning point, the
transversality coefficient, the Lyapunov exponent and the diffusion
coefficient. The relation between \eqref{eq:DS} and our result is the
one between the central limit theorem and the law of the iterated
logarithm for a Brownian motion, and the mechanism behind both is
indeed a random walk, as we now explain.

\subsection*{The mechanism}
Moving the parameter from $t$ to $t+h$ moves each jump of the density.
The jump created at the turning value has size $S_t=\rho_t(c)\fD_t$,
where $\fD_t$ is the sum of the reciprocals of the absolute values of
the one-sided derivatives of $f_t$ at $c$, and it is transported by the
dynamics to $c_k(t)$, where its size is about
$S_t/|Df_t^{k-1}(c_1(t))|$. By \eqref{eq:intro-deriv}, the point
$c_k(t)$ moves by about $h\,Df_t^{k-1}(c_1(t))\,J_t(c)$. The
contraction of the jump and the expansion of its displacement cancel
exactly, so \emph{every} jump contributes the same amount, about
$h\,S_t\,J_t(c)\,\varphi(c_k(t))$, to $\Gamma(t+h)-\Gamma(t)$. This
holds as long as the displacement is small, i.e., up to the time
\[
  n_2(h)\approx\frac{|\log h|}{\chi_t}
\]
that the chaotic dynamics needs to amplify a perturbation of size $h$ to
size one; later jumps are smeared out by mixing. Since $\rho_{t+h}$ is
again a probability density, the change of mass produced by each jump
is compensated by a renormalization, which replaces $\varphi$ by
$\hat\varphi_t=\varphi-\int\varphi\,d\mu_t$. Summing,
\begin{equation}\label{eq:heuristic}
  \Gamma(t+h)-\Gamma(t)\approx h\,S_t\,J_t(c)\sum_{k=1}^{n_2(h)}
  \hat\varphi_t(c_k(t)) .
\end{equation}
The response is therefore a Birkhoff sum along the postcritical orbit,
of length $|\log h|/\chi_t$. For a typical parameter the postcritical
orbit behaves like a typical orbit \cite{Sch11}, and its Birkhoff sums
behave like a random walk with diffusion coefficient
$\sigma_t(\varphi)$ \cite{Sch15}. Inserting the central limit theorem
for random $t$ gives \eqref{eq:DS}; inserting the law of the iterated
logarithm $\limsup_N S_N/\sqrt{2N\log\log N}=\sigma_t(\varphi)$ at a
fixed $t$, with $N=|\log h|/\chi_t$, gives exactly the constant of
Theorem~\ref{thm:A}. In this picture the logarithm in the modulus of
continuity reflects the exponential instability of the dynamics, and
the iterated logarithm reflects the diffusive behaviour of the
postcritical orbit. Making \eqref{eq:heuristic} rigorous, with an
error that is negligible at the scale of the law of the iterated
logarithm and uniform enough to allow the functional statement, is the
main task of this paper.

\subsection{Setting}

Let $[a,b]$ be a compact interval and $\eps>0$. We consider a family
$f_t\colon[0,1]\to[0,1]$, $t\in[a,b]$, of piecewise expanding unimodal
maps with a common turning point $c\in(0,1)$, i.e.,
$f_t=f_{L,t}$ on $[0,c]$ and $f_t=f_{R,t}$ on $[c,1]$, where the
increasing branch $f_{L,t}(x)$ is defined for
$(t,x)\in[a,b]\times[0,c+\eps]$, the decreasing branch $f_{R,t}(x)$
for $(t,x)\in[a,b]\times[c-\eps,1]$, and
$f_{L,t}(c)=f_{R,t}(c)$. We assume:
\begin{enumerate}[label=\textup{(H\arabic*)}]
\item\label{H1} the maps $(t,x)\to f_{L,t}(x)$ and
  $(t,x)\to f_{R,t}(x)$ are $C^2$, and their second order partial
  derivatives are Lipschitz in $(t,x)$, i.e., the family is $C^{2,1}$
  (this holds, for instance, if the family is $C^3$),
\item\label{H2} there is $\lambda>\sqrt2$ such that $|Df_{*,t}(x)|\geqslant\lambda$
  for every $t$ and $x$, and $*=L,R$,
\item\label{H3} for every $t$, the map $f_t$ is topologically mixing
  on its dynamical interval $I_t=[c_2(t),c_1(t)]$,
\item\label{H4} $\max_{t\in[a,b]}c_1(t)<1$.
\end{enumerate}
In particular, by \ref{H1}, the functions $x\to D^2f_{*,t}(x)$ and
$x\to\partial_tDf_{*,t}(x)$ have bounded variation, uniformly in $t$.
The Lipschitz condition in \ref{H1} is used in the second order Taylor
expansion of $Df$ in Lemma~\ref{lem:jacobian}, and the bounded variation
in Proposition~\ref{prop:shadowable}. The lower bound $\lambda>\sqrt2$
in \ref{H2} is used only to obtain the uniform spectral gap
\eqref{eq:gap}. If $c$ is periodic for $f_t$, its minimal period $p$ is
at least $2$ (otherwise $I_t=\{c\}$, contradicting \ref{H3}), so
$\inf|Df_t^p|\geqslant\lambda^p>2$. Under this condition the transfer
operators of the maps close to $f_t$ satisfy Lasota--Yorke bounds with
uniform constants \cite[Remarks~1 and~5]{KL99},
\cite[Section~3.2]{BS08}, while without it such uniform bounds fail in
general (see the comment after \eqref{eq:gap}). For the tent family the
slope is $t>\sqrt2$, so the condition holds. \ref{H4} is a mild
non-degeneracy condition that excludes ``full'' maps. Its main use is
Lemma~\ref{lem:E}, where it cannot simply be dropped
(Remark~\ref{rem:H4}). We write
\begin{equation} \label{eq:Lambda}
\Lambda=\sup_{t,x,*}
|Df_{*,t}(x)|
\qquad
\mbox{and}
\qquad
  \fD_t=\frac{1}{Df_{L,t}(c)}+\frac{1}{|Df_{R,t}(c)|}.
\end{equation}
The series \eqref{eq:J} converges for every $t$ (see
Section~\ref{sec:transversality} for the convention when $c$ is
periodic). For $\alpha\in(0,1]$ we denote by $C^\alpha$ the space of
$\alpha$-H\"older functions on $[0,1]$. The diffusion coefficient of
$\varphi\in C^\alpha$ with respect to $(f_t,\mu_t)$ is
\begin{equation}
\label{e.coef}
  \sigma_t^2(\varphi)=\int\hat\varphi_t^2\,d\mu_t
  +2\sum_{k\geqslant1}\int\hat\varphi_t\,(\hat\varphi_t\circ f_t^k)\,d\mu_t,
  \qquad\hat\varphi_t=\varphi-\int\varphi\,d\mu_t .
\end{equation}
The correlations decay exponentially, so the series converges absolutely
(see Lemma~\ref{lem:sigma}). Moreover,
$\sigma_t^2(\varphi)=\lim_n\frac1n\int\bigl(\sum_{i<n}\hat\varphi_t\circ f_t^i\bigr)^2d\mu_t$,
and $\sigma_t(\varphi)=0$ if and only if $\hat\varphi_t=u-u\circ f_t$ for some
$u\in L^2(\mu_t)$ \cite{Le61,Go15}. Finally, let
\[
  \cT(\varphi)=\bigl\{t\in(a,b):\ J_t(c)\ne0\ \text{ and }\
  \sigma_t(\varphi)>0\bigr\},
  \qquad
  \omega(h)=h\sqrt{|\log h|\,\log\log|\log h|}.
\]
The set $\cT(\varphi)$ is the natural one: on an open interval where
$J_t(c)\equiv0$, $\Gamma$ is differentiable \cite{BS08}, and if
$\sigma_t(\varphi)=0$ the Birkhoff sums in \eqref{eq:heuristic} do not
grow like $\sqrt N$. It has positive measure as soon as it contains a
parameter at which $c$ is not periodic (Lemma~\ref{lem:Tpositive}), but
it is empty for constant $\varphi$.

\subsection{Main results}

Our main result identifies the exact modulus of continuity of $\Gamma$
at almost every parameter.

\begin{theorem}\label{thm:A}
Assume \ref{H1}--\ref{H4} and let $\varphi\in C^\alpha$ with
$\alpha\in(0,1]$. Then, for Lebesgue almost every $t\in\cT(\varphi)$,
\begin{equation}\label{eq:thmA}
  \limsup_{h\downarrow0}\frac{\Gamma(t+h)-\Gamma(t)}{\omega(h)}
  =-\liminf_{h\downarrow0}\frac{\Gamma(t+h)-\Gamma(t)}{\omega(h)}
  =\sqrt2\,\rho_t(c)\,\fD_t\,\frac{|J_t(c)|\,\sigma_t(\varphi)}{\sqrt{\chi_t}} .
\end{equation}
The same holds for the left increments $\Gamma(t-h)-\Gamma(t)$. The
constant in \eqref{eq:thmA} is positive. In particular, $\Gamma$ is not
Lipschitz at almost every $t\in\cT(\varphi)$.
\end{theorem}

Since $\rho_t$ vanishes to the right of $c_1(t)$ and the only preimages
of points slightly below $c_1(t)$ lie close to $c$, the transfer
operator equation gives $S_t=\rho_t(c_1(t)^-)=\rho_t(c)\fD_t$
(Lemma~\ref{lem:positive}). Hence the constant in \eqref{eq:thmA} is
exactly $\sqrt2\,|\Psi_t|$, with $\Psi_t$ as in \eqref{eq:DS}: the
standard deviation $|\Psi_t|$ of the central limit theorem becomes the
envelope $\sqrt2\,|\Psi_t|$ at a fixed parameter, at the price of the
factor $\sqrt{\log\log|\log h|}$, exactly as for a Brownian motion.

Theorem~\ref{thm:A} describes the extreme values of the increments. The
next result describes their whole cluster set, and in fact their joint
behaviour across scales. Let $\cK\subset C[0,1]$ be Strassen's set,
\begin{equation}\label{eq:K}
  \cK=\Bigl\{g\in C[0,1]:\ g(0)=0,\ g\ \text{absolutely continuous},\
  \int_0^1g'(u)^2\,du\leqslant1\Bigr\}.
\end{equation}
For $t\in\cT(\varphi)$ and $0<h<1$, consider $u\in(0,1]\to X^t_h(u)\in\R$,
where
\[
  X^t_h(u)=\frac{\Gamma(t+h^u)-\Gamma(t)}{h^u\,\Psi_t\sqrt{2\tau\log\log\tau}},\qquad  \tau=|\log h|.
\]
Thus $X^t_h(u)$ is the increment of $\Gamma$ at $t$ over the scale $h^u$,
normalized in the units of the scale $h$. Since $|\log h^u|=u\tau$, and
by \eqref{eq:heuristic} the increment at the scale $h^u$ is a Birkhoff
sum of length about $u\tau/\chi_t$, the variable $u$ plays the role of
time.

\begin{theorem}\label{thm:B}
Assume \ref{H1}--\ref{H4} and let $\varphi\in C^\alpha$ with
$\alpha\in(0,1]$ and  $\delta\in(0,1)$. Then,  for Lebesgue
almost every $t\in\cT(\varphi)$ and for every positive sequence $h_j$ converging to zero there exist a subsequence along
which $X^t_{h_j}|_{[\delta,1]}$ converges in $C[\delta,1]$. Moreover, the set
of all limits of $X^t_{h_j}|_{[\delta,1]}$ along sequences
$h_j\downarrow 0$ is $\{g|_{[\delta,1]}:\ g\in\cK\}$.
\end{theorem}

The restriction to $u\geqslant\delta>0$ is natural: as $u\to0$ the
scale $h^u$ tends to $1$, and the asymptotic analysis no longer
applies. Evaluating at $u=1$ gives the cluster set of the increments.

\newpage
\begin{corollary}\label{cor:C}
For Lebesgue almost every $t\in\cT(\varphi)$, the set of limit points of
\[
  \frac{\Gamma(t+h)-\Gamma(t)}{\sqrt2\,|\Psi_t|\,\omega(h)}
\]
when $h$ goes to $0$, is the interval $[-1,1]$.
\end{corollary}

For the family of tent maps, most quantities in \eqref{eq:thmA} are
explicit.

\begin{corollary}\label{cor:tent}
Let $f_t(x)=t\min\{x,1-x\}$, $t\in[a,b]\subset(\sqrt2,2)$, and
$\varphi\in C^\alpha$. For Lebesgue almost every $t\in[a,b]$ with
$\sigma_t(\varphi)>0$,
\[
  \limsup_{h\downarrow0}\frac{\Gamma(t+h)-\Gamma(t)}{\omega(h)}
  =\frac{2\sqrt2\,\rho_t(1/2)\,|J_t(1/2)|\,\sigma_t(\varphi)}{t\sqrt{\log t}},
  \quad
  J_t(1/2)=\frac1t\sum_{k\geqslant0}\frac{f_t^{k+1}(1/2)}{Df_t^k(f_t(1/2))}\ne0 .
\]
\end{corollary}

\subsection{Strategy of the proof and discussion}
Our approach works in phase space rather than, as in \cite{DS18}, in a
space of generalized bounded variation densities \cite{Ke85}, and
follows the mechanism described above.

We first fix a typical parameter. For almost every $t\in\cT(\varphi)$
the turning point is not periodic, the family is transversal near $t$,
the postcritical orbit approaches $c$ at most polynomially fast,
$|c_j(t)-c|>j^{-2}$ for large $j$ (Proposition~\ref{prop:recurrence}),
and the Birkhoff sums $S_N(t)=\sum_{m\leqslant N}\hat\varphi_t(c_m(t))$
satisfy the law of the iterated logarithm and the almost sure
invariance principle of \cite{Sch15} (Proposition~\ref{prop:good}).
Unlike \cite{DS18}, where $\cT(\varphi)=(a,b)$ is assumed, we need
neither uniform transversality nor density of the postcritical orbit:
both hold, in the local form we need, at almost every parameter with
$J_t(c)\ne0$. Our regularity assumption \ref{H1} asks for a $C^{2,1}$
family, instead of a $C^2$ family of $C^4$ maps.

At such a parameter we compare $\int\varphi\circ f_{t+h}^n$ and
$\int\varphi\circ f_t^n$, $n\approx|\log h|$, by shadowing, following
Dolgopyat \cite{Do04}: each $x$ is paired with the point $y$ obtained by
pulling $f_{t+h}^n(x)$ back along the inverse branches of $f_t$ given by
the itinerary of $x$. The paired points contribute only $O(h)$, by decay
of correlations (Proposition~\ref{prop:shadowable}). The pairing fails
only when $c$ separates the two orbits, and up to $O(h)$ the
corresponding points are preimages of small windows $K_m\ni c$ of
length $h\,|J_t^{(m)}(c)|\,\fD_t$. These windows are the phase-space
counterpart of the moving jumps: each contributes about
$\rho_t(c)\int_{K_m}\varphi\circ f_t^m\approx h\,S_t\,J_t(c)\,\varphi(c_m(t))$
as long as $m\leqslant n_2(h)$, while for $m>n_2(h)$ the image
$f_t^m(K_m)$ is long and its contribution averages out. The polynomial
recurrence of the postcritical orbit controls the returns of the windows
to themselves and the values of the density on them, uniformly in $h$.
The outcome is Proposition~\ref{prop:expansion}: \eqref{eq:heuristic}
holds, with $\rho_t(c)$ replaced by $\rho_*(h)\to\rho_t(c)$, up to an
error $O(h\log|\log h|)$, which is negligible at the scale
$h\sqrt{|\log h|}$. Since $n_2(h)\sim|\log h|/\chi_t$ and $n_2$ takes
every large integer value, Theorem~\ref{thm:A} follows from the law of
the iterated logarithm for $S_N(t)$, and Theorem~\ref{thm:B} from
Strassen's law, via the invariance principle.

Theorem~\ref{thm:A} is the analogue, for the parameter increments of
$\Gamma$, of the law of the iterated logarithm of de Lima and Smania
\cite[Theorem~1.4]{DS19} for the space increments of the solution of the
twisted cohomological equation of a smooth expanding circle map. Other
quantitative substitutes for linear response include quantitative
statistical stability \cite{Ga18} and fractional susceptibility
functions \cite{ABLP22}. Three questions remain open. (1)~Observables of
bounded variation, such as $\mathbf 1_{[\alpha,\beta]}$: the argument
goes through if the results of \cite{Sch15} extend to them and the
postcritical orbit does not approach their discontinuities too fast.
(2)~A strong approximation by Brownian motion in the deterministic time
$|\log h|/\chi_t$ would follow from a rate in the ergodic theorem for
$\log|Df_t|$ along the postcritical orbit (Remark~\ref{rem:strong}).
(3)~For smooth unimodal families, whose densities have square-root
singularities along the postcritical orbit \cite{BBS15}, we expect an
analogue of \eqref{eq:heuristic}, and hence a law of the iterated
logarithm with a different normalization. The same is expected for
Lorenz-like maps.

 This paper supersedes arXiv:1604.03365, based
on the thesis \cite{Co14}, whose main constant is incorrect. The correct
one is \eqref{eq:thmA}, consistent with \eqref{eq:DS}. 
The present version also weakens the hypotheses, improves the arguments, and adds Theorem~\ref{thm:B}.

\subsection*{Organization}
Section~\ref{sec:prelim} collects preliminary facts on the transfer
operator and the invariant densities. Section~\ref{sec:transversality}
discusses the transversality condition and proves the polynomial
recurrence of the postcritical orbit. Sections~\ref{sec:shadow}
and~\ref{sec:shadowable} decompose $\Gamma(t+h)-\Gamma(t)$ into a
contribution of shadowable points, which is $O(h)$, and a contribution
of windows around $c$. Section~\ref{sec:windows} contains the estimates
on the windows, and Section~\ref{sec:expansion} proves the expansion
\eqref{eq:heuristic}. The main theorems are proved in
Section~\ref{sec:proofs}.

\section{Preliminaries}\label{sec:prelim}
This section fixes the notation and collects the facts on transfer operators that are used throughout: the uniform spectral gap on $BV$, the bounds for the twisted operators, and the structure of the invariant densities $\rho_s$, which are Lipschitz except for jumps located along the postcritical orbit, with exponentially small sizes.

\subsection{Notation}
Throughout, $K$ denotes a generic constant that may change from line to line and,
unless said otherwise, depends only on the family and on $\varphi$. Constants denoted by $C$, with or without a subscript, keep a fixed meaning once introduced. We
write $c_k(t)=f_t^k(c)$ for $k\geqslant0$, so that $c_0=c$, $c_1(t)$ is the
turning value and $I_t=[c_2(t),c_1(t)]$. Note that $c_2(t)>0$: indeed
$f_{R,t}$ is decreasing, $c_1(t)<1$ by \ref{H4} and $f_{R,t}(1)\geqslant0$.
We write $v_t(x)=\partial_sf_s(x)|_{s=t}$. Since $f_{L,s}(c)=f_{R,s}(c)$
for every $s$, the two branches of $v_t$ agree at $c$, so $v_t$ is
Lipschitz on $[0,1]$, uniformly in $t$. In Section~\ref{sec:shadow}
the branches are extended beyond $[0,1]$; see the beginning of
Section~\ref{sec:shadow}. Lebesgue
measure is denoted by $\Leb$. For positive quantities we write
$a\asymp b$ if $a=O(b)$ and $b=O(a)$.

\subsection{Transfer operators}
For $\ell\in\{0,1\}$ let
\[
  \cL_{s,\ell}\psi(y)=\sum_{f_s(x)=y}\frac{\psi(x)}{(Df_s(x))^\ell\,|Df_s(x)|},
\]
acting on the space $BV$ of functions of bounded variation on $[0,1]$,
with norm $\|\psi\|_{BV}=\|\psi\|_\infty+\var(\psi)$ (this is the
operator $\cL_\ell$ of \cite[Definition~2.1]{CD16}). The operator
$\cL_s=\cL_{s,0}$ is the transfer operator of $f_s$, and $\cL_{s,1}$, with the
signed weight $1/(Df_s|Df_s|)$, is used only in
Lemma~\ref{lem:twisted} and Proposition~\ref{prop:shadowable}. By the
chain rule, $Df_s^k(x)=\prod_{j<k}Df_s(f_s^jx)$, so
\[
\cL_{s,\ell}^k\psi(y)=\sum_{f_s^k(x)=y}
\frac{
\psi(x)}{(Df_s^k(x))^\ell
|Df_s^k(x)|},
\]
 and changing variables $z=f_s^k(x)$ on each branch of
$f_s^k$ gives the duality
\begin{equation}\label{eq:duality}
  \int F(f_s^kx)\,\frac{G(x)}{(Df_s^k(x))^\ell}\,dx
  =\int F(z)\,\cL_{s,\ell}^kG(z)\,dz,
  \qquad F\in L^\infty,\ G\in L^1,\ k\geqslant0 .
\end{equation}
By \ref{H1}--\ref{H3}, the operators $\cL_{s,\ell}$, $\ell\in\{0,1\}$,
satisfy a Lasota--Yorke inequality with constants independent of $s$:
there are $C_{\rm LY}\geqslant1$ and, for each $N$, $C_{{\rm LY},N}$
(nondecreasing in $N$) such that for all $s\in[a,b]$ and $\phi\in BV$,
\begin{equation}\label{eq:LY}
  \var(\cL_{s,\ell}^N\phi)\leqslant C_{\rm LY}\lambda^{-(1+\ell)N}\var(\phi)
  +C_{{\rm LY},N}\|\phi\|_\infty
\end{equation}
(this is where the bound $\lambda>\sqrt2$ in \ref{H2} is used, see
\cite[Remarks~1 and~5]{KL99} and \cite[Section~3.2]{BS08}), and each $\cL_s$ has a spectral gap on $BV$
\cite{He93}, and $s\to\cL_s$ is continuous from $BV$ to $L^1$
\cite{Ke82,KL99}. By the
perturbation theory of Keller and Liverani \cite{KL99} (see also
\cite[Section~3]{Ba00}), the size of the gap is uniform in $s\in[a,b]$. Hence
there are $C_{\rm SG}\geqslant1$ and $\theta\in(0,1)$ such that, for all $s\in[a,b]$,
$\psi\in BV$ and $n\geqslant0$,
\begin{equation}\label{eq:gap}
  \Bigl\|\cL_s^n\psi-\rho_s\int\psi\,dx\Bigr\|_{BV}\leqslant C_{\rm SG}\theta^n\|\psi\|_{BV}.
\end{equation}
In particular $\sup_s\|\rho_s\|_{BV}<\infty$, and, 
applying \eqref{eq:duality} with $\ell=0$, $F=\varphi$, $G=1$, together with \eqref{eq:gap} for $\psi=1$ and $\|\cdot\|_{L^1}\leqslant\|\cdot\|_{BV}$ on $[0,1]$, it holds
\begin{equation}\label{eq:approx}
  \Bigl|\int\varphi\,d\mu_s-\int\varphi\circ f_s^n\,dx\Bigr|\leqslant C_{\rm SG}\theta^n\|\varphi\|_\infty .
\end{equation}
Some condition such as $\lambda>\sqrt2$ is needed for \eqref{eq:gap}.
Baladi and Smania \cite[Remark~3.4]{BS08} point out that near a map
whose turning point is periodic of minimal period $p$ with
$\inf|Df^p|\leqslant2$ one does not have uniform Lasota--Yorke bounds in
general, and that the density $\rho_t$ need not depend continuously on
$t$. On the other hand, \eqref{eq:gap}, together with the continuity of
$s\to\cL_s$ from $BV$ to $L^1$,
implies that $s\to\rho_s$ is continuous in $L^1$.

For $\alpha\in(0,1]$ and $\varphi\in C^\alpha$ we write $|\varphi|_\alpha$ for its H\"older
constant and $\|\varphi\|_{C^\alpha}=\|\varphi\|_\infty+|\varphi|_\alpha$. 
We recall $\hat\varphi_t=\varphi-\int \varphi\, d\mu_t$ and the diffusion coefficient $\sigma_t^2(\varphi)$ in \eqref{e.coef}. Recall the constants $C_{\rm SG}, \theta$ as in \eqref{eq:gap} and  $\lambda> \sqrt{2}$ as in~\ref{H2}.

\begin{lemma}\label{lem:sigma}
For every
$\alpha\in(0,1]$ there is $C_1$ such that, for every
$\varphi\in C^\alpha$, $s\in[a,b]$ and $k\geqslant0$,
\[
  \Bigl|\int\hat\varphi_s\,(\hat\varphi_s\circ f_s^k)\,d\mu_s\Bigr|
  \leqslant C_1\|\varphi\|_{C^\alpha}^2\,\theta^{\alpha k/(1+\alpha)} .
\]
As a consequence, the series defining $\sigma_s^2(\varphi)$ converges
absolutely, uniformly in $s$.
\end{lemma}

\begin{proof}
Write $I_k=\int \hat\varphi_s(\hat\varphi_s\circ f_s^k)\,\rho_s\,dx$, $k\geqslant0$, and
note that $\|\hat\varphi_s\|_\infty\leqslant2\|\varphi\|_\infty$. In particular
$|I_0|\leqslant4\|\varphi\|_\infty^2$, so we may assume $k\geqslant1$. Throughout, $C_0$ denotes
a constant depending only on $C_{\rm SG},\theta$ in \eqref{eq:gap} and on $\sup_s\|\rho_s\|_{BV}$,
chosen large enough so that the estimates below hold.
Let $0<\eps<1$ and let $\varphi_\eps$ be the
piecewise linear interpolation of $\varphi$ at the points $x_i \eqdef i/N$,
$0\leqslant i\leqslant N$, with $N=\lceil1/\eps\rceil$\footnote{
On each $[x_i,x_{i+1}]$ write $x=(1-\lambda)x_i+\lambda x_{i+1}$ with $\lambda\in[0,1]$, then $\varphi_\eps(x)=(1-\lambda)\varphi(x_i)+\lambda\varphi(x_{i+1})$.}. Since $\eps/2\leqslant1/N\leqslant\eps$,
for each $x\in[x_i,x_{i+1}]$ the value $\varphi_\eps(x)$ is a convex
combination of $\varphi(x_i)$ and $\varphi(x_{i+1})$, and the slopes are
bounded by $|\varphi|_\alpha N^{1-\alpha}$, we have
\[
  \|\varphi-\varphi_\eps\|_\infty\leqslant|\varphi|_\alpha\eps^\alpha,\qquad
  \|\varphi_\eps\|_\infty\leqslant\|\varphi\|_\infty,\qquad
  \mathrm{Lip}(\varphi_\eps)\leqslant2^{1-\alpha}|\varphi|_\alpha\eps^{\alpha-1}.
\]
Consider $G=(\varphi_\eps-\int\varphi\,d\mu_s)\rho_s$. Since $BV$ is a Banach
algebra for $\|\cdot\|_{BV}$, $\var(\varphi_\eps)\leqslant\mathrm{Lip}(\varphi_\eps)
\leqslant2|\varphi|_\alpha\eps^{-1}$ and $\sup_s\|\rho_s\|_{BV}<\infty$, we get
$\|G\|_{BV}\leqslant C_0\|\varphi\|_{C^\alpha}\eps^{-1}$. Moreover
$\hat\varphi_s\rho_s-G=(\varphi-\varphi_\eps)\rho_s$, so
\[
  \Bigl|I_k-\int(\hat\varphi_s\circ f_s^k)\,G\,dx\Bigr|
  \leqslant\|\hat\varphi_s\|_\infty\|\varphi-\varphi_\eps\|_\infty\int\rho_s\,dx
  \leqslant2\|\varphi\|_\infty|\varphi|_\alpha\eps^\alpha .
\]

By \eqref{eq:duality} with $\ell=0$, and
since $\int\hat\varphi_s\rho_s\,dx=0$,
\[
  \int(\hat\varphi_s\circ f_s^k)\,G\,dx
  =\int\hat\varphi_s\,\cL_s^kG\,dx
  =\int\hat\varphi_s\Bigl(\cL_s^kG-\rho_s\int G\,dx\Bigr)dx .
\]
Using $\|\cdot\|_{L^1}\leqslant\|\cdot\|_{BV}$ and \eqref{eq:gap}, the absolute
value of this is at most
$2\|\varphi\|_\infty C_{\rm SG}\theta^k\|G\|_{BV}\leqslant
C_0\|\varphi\|_\infty\|\varphi\|_{C^\alpha}\theta^k\eps^{-1}$. Now we choose an appropriate $\eps$. Since
$|I_k|\leqslant C_0\|\varphi\|_{C^\alpha}^2(\eps^\alpha+\theta^k\eps^{-1})$,
taking $\eps=\theta^{k/(1+\alpha)}\in(0,1)$ (recall $k\geqslant1$), it holds
$\eps^\alpha= \theta^k\eps^{-1}=\theta^{\alpha k/(1+\alpha)}$, which proves the bound
with $C_1\eqdef\max\{4,2C_0\}$. This constant does not depend on $s$, $k$ or $\varphi$.

Finally, if $q=\theta^{\alpha/(1+\alpha)}<1$, then the
terms of the series \eqref{e.coef} are bounded by
$C_1\|\varphi\|_{C^\alpha}^2q^k$, uniformly in $s$, so the series
converges absolutely and uniformly in $s$.
\end{proof}

\begin{lemma}\label{lem:twisted}
For every $\bar\lambda\in(1,\lambda)$
there is $C_{\bar\lambda}$ such that 
for every $s\in[a,b]$, $n\geqslant 0$ and $\psi\in BV$, it holds
$$
\|\cL^n_{s,1}\psi\|_{BV}\leqslant C_{\bar\lambda}\bar\lambda^{-n}
\|\psi\|_{BV}.
$$
\end{lemma}

\begin{proof}
For a single map, $\cL_{s,1}$ is the operator $\cL_1$ of
\cite[Definition~2.1]{CD16}, and \cite[Proposition~2.4(b)]{CD16} (with
$k=1$, $m_1=1$) gives the bound for some $\bar\lambda>1$, without
uniformity in $s$. We give the argument for every
$\bar\lambda\in(1,\lambda)$, uniformly in $s$, with an explicit constant.
The operator $\cL_{s,1}$ is the transfer operator with weight
$g_s=1/(Df_s|Df_s|)$, and $|g_s|\leqslant|Df_s|^{-2}$. Its iterates satisfy
\eqref{eq:LY} with $\ell=1$.
Moreover $|\cL_{s,1}^n\psi|\leqslant\lambda^{-n}\cL_s^n|\psi|$ pointwise, so
$\|\cL_{s,1}^n\psi\|_\infty\leqslant K\lambda^{-n}\|\psi\|_\infty$, where
$K=\sup_{s,m}\|\cL_s^m\mathbf 1\|_\infty$ is finite by \eqref{eq:gap}.
Fix $N$ with $\lambda^N\geqslant2C_{\rm LY}$, let
$w_n=\var(\cL_{s,1}^n\psi)$ and
$M=\lambda^N\max\{C_{\rm LY}+C_{{\rm LY},N},\,2C_{{\rm LY},N}K\}$. We show
by induction on $n\geqslant0$ that $w_n\leqslant M\lambda^{-n}\|\psi\|_{BV}$. For $0\leqslant n<N$, \eqref{eq:LY} gives
$w_n\leqslant(C_{\rm LY}+C_{{\rm LY},N})\|\psi\|_{BV}\leqslant M\lambda^{-n}\|\psi\|_{BV}$.
For $n\geqslant N$, applying \eqref{eq:LY} to $\phi=\cL_{s,1}^{n-N}\psi$ and
the previous bound,
\[
  w_n\leqslant\tfrac12\lambda^{-N}w_{n-N}+C_{{\rm LY},N}K\lambda^{-(n-N)}\|\psi\|_\infty
  \leqslant\bigl(\tfrac12M+C_{{\rm LY},N}K\lambda^N\bigr)\lambda^{-n}\|\psi\|_{BV}
  \leqslant M\lambda^{-n}\|\psi\|_{BV}.
\]
Adding the bound for the sup norm,
\[
  \|\cL_{s,1}^n\psi\|_{BV}\leqslant C_2\lambda^{-n}\|\psi\|_{BV},
  \qquad C_2=M+K .
\]
Since $\lambda^{-n}\leqslant\bar\lambda^{-n}$, the lemma holds with
$C_{\bar\lambda}=C_2$ for every $\bar\lambda\in(1,\lambda)$.
\end{proof}

\subsection{Structure of the invariant densities}
We decompose each invariant density as $\rho_s=\rho_s^{\rm reg}+\rho_s^{\rm sal}$, a Lipschitz regular part plus a saltus part made of jumps at the points of the postcritical orbit, with exponentially decaying tails (Lemma~\ref{lem:decomp}). As consequences we obtain the continuity of $\rho_s(c)$ in $s$ at non-periodic parameters and the identity $S_t=\rho_t(c)\fD_t$ for the first jump (Lemmas~\ref{lem:contc} and~\ref{lem:positive}).

Following~\cite{Ba07,RSN90}, every $\psi\in BV$ whose
discontinuities are regular (i.e.\ $\psi(x)=\frac12(\psi(x^-)+\psi(x^+))$)
can be written uniquely as $\psi=\psi^{\rm reg}+\psi^{\rm sal}$, where
$\psi^{\rm reg}$ is a continuous function of bounded variation and $\psi^{\rm sal}=\sum_us_uH_u$ is a sum of
jumps $s_u$ at $u$ with $\sum_u|s_u|\leqslant\var(\psi)$. Here $H_u(x)=-1$ for $x<u$,
$H_u(u)=-\frac12$ and $H_u(x)=0$ for $x>u$. We take this normalization
of $\rho_s$ at its jump points, which does not change $\mu_s$.

Recall that $c_k(s)=f_s^k(c)$, $k\geqslant1$, denotes the postcritical orbit
of $f_s$. For $s\in[a,b]$ and $k\geqslant1$, let
\[
  \beta_k(s)=\begin{cases}
    \rho_s(c_k(s)^+)-\rho_s(c_k(s)^-) & \text{if } c_k(s)\ne c_{k'}(s) \text{ for all } 1\leqslant k'<k,\\[2pt]
    0 & \text{otherwise.}
  \end{cases}
\]
Thus $\beta_k(s)$ is the jump of $\rho_s$ at $c_k(s)$, and each point of the postcritical orbit is counted once.
Recall the constants $C_{\rm SG}, \theta$ as in \eqref{eq:gap}.

The next lemma shows that
$\rho_s$ has no other jumps, so that
$\rho_s^{\rm sal}=\sum_{k\geqslant1}\beta_k(s)H_{c_k(s)}$.

\begin{lemma}\label{lem:decomp}
There exist constants $L$ and $M$ such that for every
$s\in[a,b]$,
\[
  \rho_s=\rho_s^{\rm reg}+\sum_{k\geqslant1}\beta_k(s)H_{c_k(s)},
\]
where 
$\rho_s^{\rm reg}$ is $L$-Lipschitz with  $\|\rho_s^{\rm reg}\|_\infty\leqslant L$
and for all $j\geqslant0$ it holds
\begin{equation}\label{eq:tail}
  \sum_{k>j}|\beta_k(s)|\leqslant MC_{SG}\theta^j.
\end{equation}
\end{lemma}

\begin{proof}
We begin by considering an auxiliary $C^2$ function $u_0\geqslant0$ supported in $(0,1)$ with
$\int u_0=1$, and let $\rho_s^{(j)}=\cL_s^j u_0$. If $\psi$ is
continuous on $[0,1]$ except at finitely many points of $(0,1)$ and
vanishes at $0$ and $1$, then $\cL_s\psi$ has the same properties, with
the new discontinuities contained in $f_s(\{\text{old ones}\})\cup
\{c_1(s)\}$. Indeed, the number of preimages changes only at $f_s(0)$,
$f_s(1)$ and $c_1(s)$. At the first two, the missing term is $\psi$
evaluated near $0$ or $1$, which is small, and $\cL_s\psi$ vanishes near
$1$ by \ref{H4} and at $0$ because the preimages of $0$ are among
$\{0,1\}$. By induction, $\rho^{(j)}_s$ is continuous off
$\{c_1(s),\dots,c_j(s)\}\subset(0,1)$ and $C^1$ on each component of
the complement.

We now study the Lipschitz regularity of $\rho^{\rm reg}_s$. Off these points, differentiating
$\cL_s^j u_0(y)=\sum_{f_s^j(x)=y}u_0(x)/|Df_s^j(x)|$ gives
\[
  \bigl|(\rho_s^{(j)})'(y)\bigr|
  \leqslant K\,\cL_s^j u_0(y)+\lambda^{-j}\cL_s^j|u_0'|(y)\leqslant K' ,
\]
where $K$ bounds $|D^2f_s^j/(Df_s^j)^2|$ (bounded distortion, uniform in
$s$ and $j$ by \ref{H1}--\ref{H2}) and $K'$ also depends on
$\sup_{s,j}\|\cL_s^j\|_{L^\infty\to L^\infty}$ (finite by \eqref{eq:gap})
and on $\|u_0\|_{C^1}$. The regular part of $\rho_s^{(j)}$ has the
same derivative off the jump points and is continuous, so it is
$K'$-Lipschitz. The map $\psi\to\psi^{\rm reg}$ is linear and
$\|\psi^{\rm reg}\|_\infty\leqslant\var(\psi^{\rm reg})\leqslant\var(\psi)$ for functions
vanishing near $1$. Since $\rho_s^{(j)}\to\rho_s$ in $BV$ by
\eqref{eq:gap}, $(\rho_s^{(j)})^{\rm reg}\to\rho_s^{\rm reg}$ uniformly, so
$\rho_s^{\rm reg}$ is $K'$-Lipschitz, and it is bounded by the same
argument. Take $L=\max\{K',\sup_s\var\rho_s\}$.

We now study $\rho^{\rm sal}_s$. By \eqref{eq:gap},
$\var(\rho_s-\rho_s^{(j)})\leqslant C_{\rm{SG}}\|u_0\|_{BV}\theta^j$. The jumps of two $BV$
functions at a point differ by at most the variation of their
difference. Hence every jump point $u$ of $\rho_s$ is a jump point of
$\rho_s^{(j)}$ for $j$ large, so $u\in\{c_k(s)\}_{k\geqslant1}$. If
$u\notin\{c_1(s),\dots,c_j(s)\}$, the jump of $\rho_s$ at $u$ equals the
jump of $\rho_s-\rho_s^{(j)}$ there. Summing over such $u$ gives
\eqref{eq:tail} with 
$M=\|u_0\|_{BV}$.
\end{proof}

\begin{lemma}\label{lem:contc}
Let $t\in[a,b]$ be such that $c$ is not periodic under $f_t$. Then
$\|\rho_s^{\rm reg}-\rho_t^{\rm reg}\|_\infty\to0$ and $\rho_s(c)\to\rho_t(c)$
as $s\to t$.
\end{lemma}

\begin{proof}
It suffices to show that every sequence $s_j\to t$ has a subsequence
along which both convergences hold.

By Lemma~\ref{lem:decomp} and the Arzel\`a--Ascoli theorem, after
passing to a subsequence, $\rho_{s_j}^{\rm reg}\to g$ uniformly for some
continuous $g$, and, by a diagonal argument, $\beta_k(s_j)\to\beta_k^*$
for every $k$. By \eqref{eq:tail}, $\sum_{k>N}|\beta_k^*|\leqslant MC_{\rm{SG}}
\theta^N$.
Since $s\to c_k(s)$ is continuous and $\|H_u-H_{u'}\|_{L^1}=|u-u'|$,
the saltus parts $ \rho_{s_j}^{\rm sal}$ converge in $L^1$ to $\sigma^*=\sum_k\beta_k^*
H_{c_k(t)}$: for every $N$, the $L^1$ distance is at most
$\sum_{k\leqslant N}\|\beta_k(s_j)H_{c_k(s_j)}-\beta_k^*H_{c_k(t)}\|_{L^1}
+2MC_{\rm{SG}}\theta^N$.

The map $s\to\rho_s\in L^1$ is continuous \cite{Ke82} (see also \cite{KL99}).
Hence $\rho_t=g+\sigma^*$ almost everywhere, i.e.,
$\rho_t^{\rm reg}-g=\sigma^*-\rho_t^{\rm sal}$ a.e. The left-hand side is
continuous, while the right-hand side is a sum of jumps with summable
coefficients, so it has one-sided limits everywhere, and its total jump
at each point must vanish. A sum of jumps with vanishing total jumps is
zero. Hence $g=\rho_t^{\rm reg}$ and $\sigma^*=\rho_t^{\rm sal}$ a.e.

Finally, since $c$ is not periodic, $c_k(t)\ne c$ for every $k\geqslant1$, so
$H_{c_k(s_j)}(c)\to H_{c_k(t)}(c)$ for each $k$. Using \eqref{eq:tail}
to control the tails, $\rho_{s_j}^{\rm sal}(c)\to\sigma^*(c)$. Both
$\sigma^*$ and $\rho_t^{\rm sal}$ are continuous at $c$ and agree a.e.\
near $c$, so $\sigma^*(c)=\rho_t^{\rm sal}(c)$, and therefore
$\rho_{s_j}(c)\to\rho_t^{\rm reg}(c)+\rho_t^{\rm sal}(c)=\rho_t(c)$.
\end{proof}

\begin{lemma}\label{lem:positive}
If $c$ is not periodic under $f_t$, then $x\to \rho_t(x)$ is continuous at $c$,
$\rho_t(c)>0$, and the jump of $\rho_t$ at $c_1(t)$ is
$S_t=\rho_t(c)\fD_t$, where $S_t:=\rho_t(c_1(t)^-)-\rho_t(c_1(t)^+)=-\beta_1(t)$.
\end{lemma}

\begin{proof}
By Lemma~\ref{lem:decomp},
$\rho_t=\rho_t^{\rm reg}+\sum_{k\geqslant1}\beta_k(t)H_{c_k(t)}$, where
$\rho_t^{\rm reg}$ is Lipschitz and $\sum_{k\geqslant1}|\beta_k(t)|<\infty$
by~\eqref{eq:tail}. Since $c$ is not periodic, $c\neq c_k(t)$ for every
$k\geqslant1$, so each $H_{c_k(t)}$ is continuous at $c$, and the series
converges uniformly. Hence $\rho_t$ is continuous at $c$. Since $\rho_t\in BV$ is not a.e.\ zero, there are
an open interval $U$ and $\delta>0$ with $\rho_t\geqslant\delta$ on $U$. As
the lengths of the images of an interval grow by a factor $\lambda$ at
each step until it contains $c$, there is a first $k\geqslant0$ such that
$f_t^k(U)\ni c$. Then $f_t^k|_U$ is a homeomorphism onto an open
interval containing $c$, and $\rho_t=\cL_t^k\rho_t\geqslant\delta\Lambda^{-k}$
on it, with $\Lambda$ is as in~\eqref{eq:Lambda}. Hence $\rho_t(c)>0$. Finally, by \ref{H4} and the shape of
$f_t$, every $y<c_1(t)$ close to $c_1(t)$ has exactly two preimages,
both close to $c$. Letting $y\uparrow c_1(t)$ in $\rho_t=\cL_t\rho_t$
gives $\rho_t(c_1(t)^-)=\rho_t(c)\fD_t$, while $\rho_t=0$ on
$(c_1(t),1]$.
\end{proof}

\section{Transversality and recurrence of the postcritical orbit}\label{sec:transversality}
In this section we study the transversality coefficient $J_s(c)$ and show that on a transversal interval the postcritical points $c_n(s)$ move monotonically and with bounded distortion in the parameter. From this we derive that, for almost every parameter, the postcritical
orbit approaches $c$ at most polynomially fast
(Proposition~\ref{prop:recurrence}), and that almost every
$t\in\cT(\varphi)$ is a \emph{good parameter}, meaning that the
postcritical orbit of $f_t$ behaves like a $\mu_t$-typical orbit
(Proposition~\ref{prop:good}).

\subsection{The transversality coefficient}
For $s\in[a,b]$ and $n\geqslant1$, consider
\[
  J_s(c)=\lim_{n\to\infty}J_s^{(n)}(c)  \quad  \mbox{where}  \quad
  J_s^{(n)}(c)=\sum_{k=0}^{n-1}\frac{v_s(c_k(s))}{Df_s^k(c_1(s))}
  \quad \mbox{and} \quad v_s=\partial_tf_t|_{t=s}.
\]
Since $|v_s|\leqslant K$ and $|Df_s^k|\geqslant\lambda^k$,
\begin{equation}\label{eq:Jtail}
  |J_s(c)-J_s^{(n)}(c)|\leqslant C_{\rm tail}\lambda^{-n},\qquad
  |J_s^{(n)}(c)|\leqslant C_J,
\end{equation}
for constants $C_{\rm tail},C_J$ independent of $s$ and $n$.

If $c$ is not periodic under $f_s$, then
$c_k(s)\neq c$ for all $k\geqslant1$, so every term of $J_s(c)$ is well
defined. Moreover, if $c$ is not periodic under $f_{t_0}$, each
$J^{(n)}_s(c)$ is continuous at $t_0$, and by~\eqref{eq:Jtail} so is
$J_s(c)$.

If $c_j(s)=c$ for some $j\geqslant1$, the factor
$Df_s(c_j(s))$ in $Df_s^k(c_1(s))$, $k\geqslant j$, is ambiguous. In this
case $J_s^{(n)}(c)$ and $J_s(c)$ are defined with either choice of the
branch at $c$, and we shall always specify which one is used
(\eqref{eq:Jtail} holds for every choice). If $c$ has minimal period $k$,
then $c_{rk+i}=c_i$, and summing in blocks of length $k$ gives
\begin{equation}\label{eq:Jperiodic}
  J_s(c)=\frac{J_s^{(k)}(c)}{1-Df_s^k(c_1(s))^{-1}},
\end{equation}
where $J_s^{(k)}(c)$ does not depend on the choice of branches (only
$c_1,\dots,c_{k-1}\neq c$ enter it). Hence whether $J_s(c)=0$ does not
depend on that choice. At such parameters $s\to J_s(c)$ has in
general small jumps.

Differentiating $c_{j+1}(s)=f_s(c_j(s))$ and iterating gives, on any
interval of parameters on which each of $c_1(s),\dots,c_{n-1}(s)$ stays
in a fixed closed branch domain $[0,c]$ or $[c,1]$ (using those
branches),
\begin{equation}\label{eq:dcn}
  \partial_sc_n(s)=Df_s^{n-1}(c_1(s))\,J_s^{(n)}(c).
\end{equation}

\begin{definition}[windows and transversal
intervals]
Let $I\subseteq[a,b]$ be a compact interval and $n\geqslant1$. A \emph{window
of order $n$} in $I$ is a maximal subinterval $w\subseteq I$ such that,
$c_j(w)\subset  [0,c]$ or  $c_j(w)\subset [c,1]$ for every $1\leqslant j\leqslant n$. In particular $c_j(s) \neq c$ for $s$ in the interior of $w$.

If $w$ is a window of order $n-1$, let
$\sigma_j=L$ if $c_j(w)\subseteq[0,c]$ and $\sigma_j=R$ if
$c_j(w)\subseteq[c,1]$, with $1\leqslant j\leqslant n-1$. We compute $J^{(n)}_s(c)$, $s\in w$,  using
$Df_s(c_j(s))=Df_{\sigma_j,s}(c_j(s))$, also when $c_j(s)=c$. With
this choice, \eqref{eq:dcn} holds on $w$.
 We say that $I$ is a \emph{transversal
interval} if there are $\eps_I>0$ and $n_0\geqslant1$ such that
\begin{equation}\label{eq:transv}
  |J_s^{(n)}(c)|\geqslant\eps_I\quad \,\text{for every}\,\,  n\geqslant n_0,\ \text{windows}\,\,\,  w \subseteq I \text{ of order } n-1,\,\,\text{and}\,\, s\in w .
\end{equation}
\end{definition}

\begin{figure}[h]
\begin{overpic}[scale=.6,
]{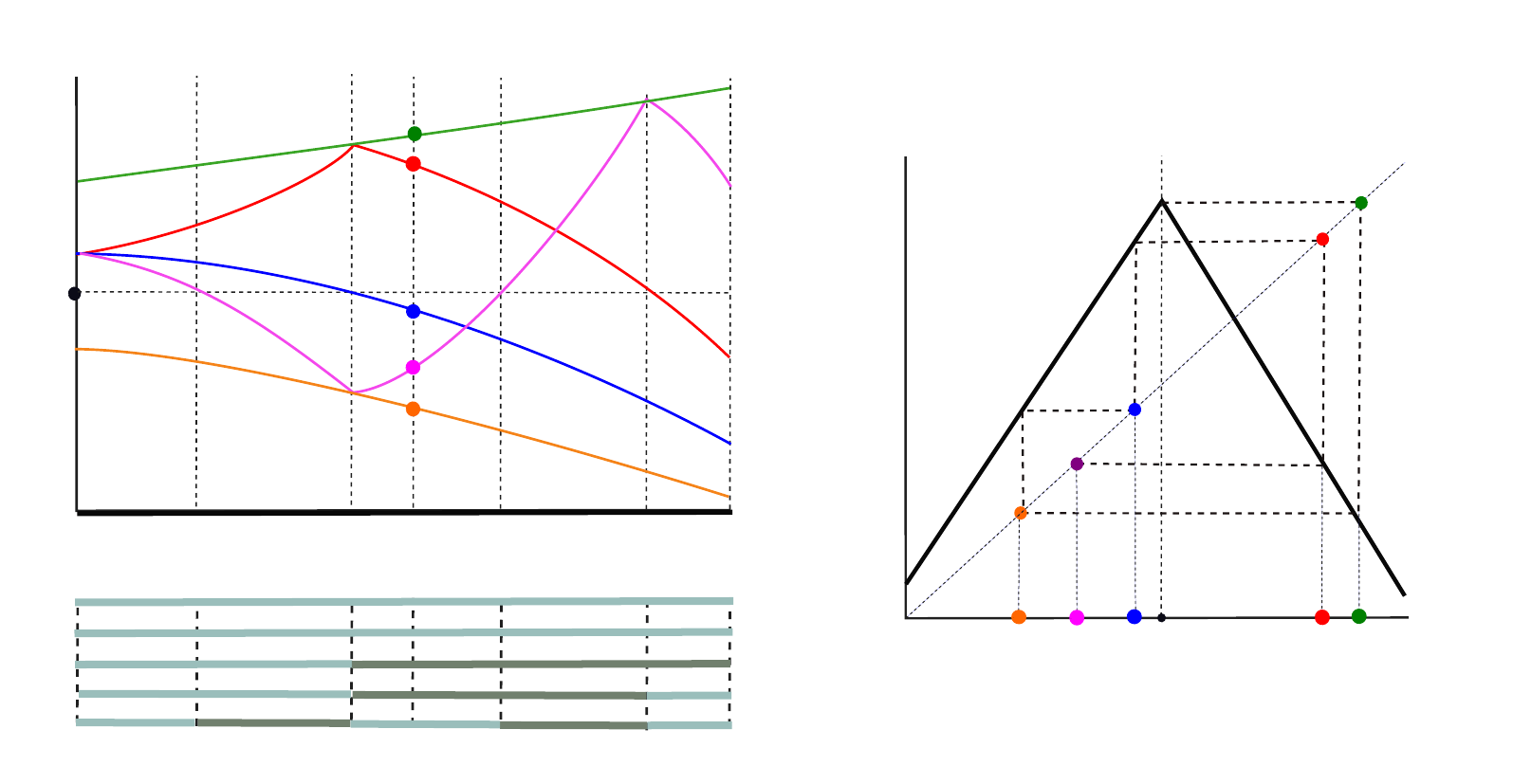}
	        \put(89,8){ \textcolor{PineGreen}{$c_1(t_0)$}}
	                \put(82,8){ \textcolor{red}{$c_4(t_0)$}}
	                	        \put(74,8){ \textcolor{blue}{$c_3(t_0)$}}
		         	        \put(67.5,8){ \textcolor{Magenta}{$c_5(t_0)$}}
	                \put(61.5,8){ \textcolor{Orange}{$c_2(t_0)$}}
	         \put(68.5,36){\Large $f_{t_0}$}	
	  \put(49.5,46){  \textcolor{PineGreen}{$c_1(t)$}}
	   \put(49.5,39){ \textcolor{Magenta}{$c_5(t)$}}
	    \put(49.5,27){ \textcolor{red}{$c_4(t)$}}
	    \put(49.5,22){ \textcolor{blue}{$c_3(t)$}}
	    \put(49.5,18){ \textcolor{Orange}{$c_2(t)$}}
	    \put(3,46){$1$}
	     \put(3,32){$c$}
	      \put(3,18){$0$}
	  \put(3,11.5){$1$}
	   \put(3,9.5){$2$}
	    \put(3,7.5){$3$}
	    \put(3,5.5){$4$}
	    \put(3,3.5){$5$}
	   \put(5,15){$a$}
	    \put(48,15){$b$}
	        \put(26.5,15){$t_0$}
	            \put(27,-2){(a)}
	              \put(76,-2){(b)}
                 \end{overpic}
		\vspace{.1cm}
		\caption{(a) the curves $t\in[a,b]  \to  c_j(t)$, $j\leqslant5$, and below
them the windows of order $n\leqslant5$ for $I=[a,b]$. (b) the first five iterates of $c$ under $f_{t_0}$.}
		\label{fig:windows}
\end{figure}

Thus the windows of order $n$ are the maximal subintervals of $I$ on which the itinerary of $c$ up to time $n$ is constant, and each window of order $n-1$ is split by the zeros of $c_n(t)-c$ into windows of order $n$, see Figure~\ref{fig:windows}.

Condition \eqref{eq:transv} says that
$|\partial_sc_n(s)|\asymp|Df_s^{n-1}(c_1(s))|$ for $n\geqslant n_0$, which is
the transversality condition of \cite{Sch11,Sch15}.

\begin{lemma}\label{lem:transv} $\,$
\begin{enumerate}[label=\textup{(\alph*)}]
\item If $c$ is not periodic under $f_{t_0}$ and $J_{t_0}(c)\ne0$, then
  $t_0$ is in the interior of a transversal interval.
\item For almost every $s\in[a,b]$ with $J_s(c)\ne0$, the point $c$ is
  not periodic under $f_s$. Moreover, on a transversal interval,  $c$ is
  not periodic under $f_s$ for almost every $s$.
\end{enumerate}
\end{lemma}

\begin{proof}
(a) Let $\eps=|J_{t_0}(c)|$ and choose $N$ with $C_{\rm tail}\lambda^{-N}<\eps/4$.
Since $c_j(t_0)\ne c$ for $j\leqslant N$, there is a compact interval $I$
containing $t_0$ in its interior on which $c_j(s)\ne c$ for $1\leqslant j\leqslant
N$ and $|J_s^{(N)}(c)-J_{t_0}^{(N)}(c)|<\eps/4$ for every $s\in I$. Let $n\geqslant N$, let $w$ be
a window of order $n-1$ in $I$ and $s\in w$. By \eqref{eq:Jtail},
applied at $t_0$ and to the tail $J_s^{(n)}-J_s^{(N)}$, we have
$|J_{t_0}^{(N)}(c)|\geqslant\eps-C_{\rm tail}\lambda^{-N}\geqslant3\eps/4$, and hence
$|J^{(n)}_s(c)|\geqslant|J_{t_0}^{(N)}(c)|-\eps/4-C_{\rm tail}\lambda^{-N}\geqslant\eps/4$.
So $I$ is transversal with $\eps_I=\eps/4$ and $n_0=N$.

(b) Let $Q_k$ be the set of $s$ such that $c$ has minimal period $k$
under $f_s$. Let $s_*\in Q_k$ be a Lebesgue density point of $Q_k$.
Near $s_*$ we have $c_j(s)\ne c$ for $1\leqslant j<k$, so $c_k$ is $C^1$ near
$s_*$ by \eqref{eq:dcn}. Since $c_k-c$ vanishes on $Q_k$, which
accumulates at $s_*$, we get $\partial_sc_k(s_*)=0$, hence
$J_{s_*}^{(k)}(c)=0$, and $J_{s_*}(c)=0$ by \eqref{eq:Jperiodic}. Since
almost every point of $Q_k$ is a density point, $Q_k\cap\{J_s(c)\ne0\}$
is null, and so is the union over $k$. If $s_*$ belongs to a
transversal interval, then $c_{rk}(s)=c$ for $s\in Q_k$ and every
$r\geqslant1$, and the same argument applied to $c_{rk}$ gives
$J^{(rk)}_{s_*}(c)=J^{(k)}_{s_*}(c)\sum_{i<r}Df^k_{s_*}(c_1(s_*))^{-i}=0$ for
the branches of a window of order $rk-1$ containing $s_*$, which
contradicts \eqref{eq:transv} for $rk\geqslant n_0$.
\end{proof}

We shall use the following simple principle repeatedly.

\begin{lemma}[localization]\label{lem:local}
Let $T\subseteq[a,b]$ and $P\subseteq[a,b]$ be measurable. Suppose
that for almost every $t_0\in T$ there is $\eps>0$ such that almost
every $t\in[t_0,t_0+\eps]$ belongs to $P$. Then almost every $t\in T$
belongs to $P$.
\end{lemma}

\begin{proof}
If $B=T\setminus P$ had positive measure, we could pick $t_0\in B$ that
is a density point of $B$ and satisfies the hypothesis. Then
$\Leb(B\cap[t_0,t_0+\eps])>0$, a contradiction.
\end{proof}

The next lemma says when Theorem~\ref{thm:A} is not vacuous, i.e.,
when $\cT(\varphi)$ has positive Lebesgue measure. This is not
automatic: $\cT(\varphi)=\emptyset$ if $\varphi$ is constant, or if the
family stays in a single topological class, so that $J_t(c)\equiv0$.

\begin{lemma}\label{lem:Tpositive}
Let $\varphi\in C^\alpha$.
\begin{enumerate}[label=\textup{(\alph*)}]
\item The map $t\to\sigma_t^2(\varphi)$ is continuous on $[a,b]$.
\item If $t_0\in\cT(\varphi)$ and $c$ is not periodic under $f_{t_0}$,
  then $\cT(\varphi)$ contains a neighbourhood of $t_0$.
\item $\Leb(\cT(\varphi))>0$ if and only if there is $t_0\in\cT(\varphi)$
  such that $c$ is not periodic under $f_{t_0}$.
\end{enumerate}
\end{lemma}

\begin{proof}
(a) Write $\mathcal C_k(t)=\int\hat\varphi_t\,(\hat\varphi_t\circ f_t^k)\,d\mu_t$,
so that $\sigma_t^2(\varphi)=\mathcal C_0(t)+2\sum_{k\geqslant1}\mathcal C_k(t)$. By
Lemma~\ref{lem:sigma},
\begin{equation}\label{eq:Ckunif}
  |\mathcal C_k(t)|\leqslant C_1\|\varphi\|_{C^\alpha}^2\,\theta^{\alpha k/(1+\alpha)}
  \qquad\text{for all } t\in[a,b],\ k\geqslant0. 
\end{equation}
By \eqref{eq:Ckunif} the series for $\sigma_t^2(\varphi)$ converges
uniformly in $t$, so it suffices to show that each $\mathcal C_k$ is continuous.
By invariance,
$\mathcal C_k(t)=\int\varphi\,(\varphi\circ f_t^k)\,\rho_t\,dx
-\bigl(\int\varphi\,\rho_t\,dx\bigr)^2$. The map
$(t,x)\to f_t^k(x)$ is continuous on $[a,b]\times[0,1]$, hence
uniformly continuous, so $\varphi\circ f_s^k\to\varphi\circ f_t^k$
uniformly as $s\to t$. Together with the continuity of
$s\to\rho_s\in L^1$, this gives the continuity of $\mathcal C_k$.

(b) By Lemma~\ref{lem:transv}(a) and its proof, $|J_s(c)|\geqslant|J_{t_0}(c)|/4>0$
on a neighbourhood of $t_0$, and by (a), $\sigma_s(\varphi)>0$ on a
neighbourhood of $t_0$.

(c) If such a $t_0$ exists, $\cT(\varphi)$ contains an interval by
(b). Conversely, if $\Leb(\cT(\varphi))>0$, then by
Lemma~\ref{lem:transv}(b) the point $c$ is not periodic under $f_t$
for almost every $t\in\cT(\varphi)$, and in particular for some
$t\in\cT(\varphi)$.
\end{proof}

\begin{remark}  
For the tent family of Corollary~\ref{cor:tent} one has $J_t(1/2)\neq0$
at every parameter $t$ at which $1/2$ is not periodic, hence at almost
every $t$ (see the proof of Corollary~\ref{cor:tent}). By
Lemma~\ref{lem:Tpositive}(a), the set $\{t:\sigma_t(\varphi)>0\}$ is
open, so $\cT(\varphi)$ coincides, up to a null set, with an open set.
In particular, it is either null or of positive Lebesgue measure.
\end{remark}

\subsection{Parameter distortion}
Throughout this  subsection, $I$ is a transversal interval, with constants
$\eps_I$, $n_0$, and we write $\eps_1=\eps_I$.

\begin{lemma}\label{lem:pardist}
There are constants $C_\partial,C_d\geqslant1$ such that, for every $n\geqslant n_0$ and
every window $w$ of order $n-1$, it holds
\begin{enumerate}[label=\textup{(\alph*)}]
\item $s\to c_n(s)$ is strictly monotone on $w$,
  $|\partial_sc_n(s)|\geqslant\eps_1\lambda^{n-1}$, and
  $\Leb(w)\leqslant\eps_1^{-1}\lambda^{-(n-1)}$,
\item $|\partial_sc_j(s)|\leqslant C_\partial\lambda^{-(n-j)}|\partial_sc_n(s)|$ for
  all $1\leqslant j\leqslant n$ and $s\in w$,
\item $C_d^{-1}\leqslant|\partial_sc_n(s)|/|\partial_sc_n(s')|\leqslant C_d$ for all
  $s,s'\in w$.
\end{enumerate}
\end{lemma}

\begin{proof}
On $w$, $c_n$ is $C^1$ and \eqref{eq:dcn} holds.

(a) $s\to J^{(n)}_s(c)$ is continuous on $w$ and, by \eqref{eq:transv}, does
not vanish, so it has constant sign. The sign of $Df_s^{n-1}(c_1(s))$
is fixed by the itinerary, which is constant on $w$. Hence
$\partial_sc_n$ has constant sign, and $|\partial_sc_n(s)|\geqslant
\eps_1|Df_s^{n-1}(c_1(s))|\geqslant\eps_1\lambda^{n-1}$. Since $c_n(w)\subseteq[0,1]$, the mean value theorem gives $\Leb(w)\inf_w|\partial_s c_n|\leqslant\Leb(c_n(w))\leqslant1$.

(b) If $j\geqslant n_0$, then by \eqref{eq:dcn}, \eqref{eq:Jtail} and
$|Df_s^{n-1}(c_1(s))|\geqslant|Df_s^{j-1}(c_1(s))|\lambda^{n-j}$,
\[
  |\partial_sc_j(s)|\leqslant C_J|Df_s^{j-1}(c_1(s))|\leqslant C_J\lambda^{-(n-j)}
  |Df_s^{n-1}(c_1(s))|\leqslant\frac{C_J}{\eps_1}\lambda^{-(n-j)}|\partial_sc_n(s)| .
\]
If $j<n_0$, then $|\partial_sc_j(s)|\leqslant C_J\Lambda^{n_0}$, with $\Lambda$ as in ~\eqref{eq:Lambda}, while
$|\partial_sc_n(s)|\geqslant\eps_1\lambda^{n-1}$. Hence the claim holds with $C_\partial=C_J\Lambda^{n_0}/\eps_1$.

(c) By \eqref{eq:dcn},
\[
  \log\frac{|\partial_sc_n(s)|}{|\partial_sc_n(s')|}
  =\sum_{j=1}^{n-1}\bigl(\log|Df_s(c_j(s))|-\log|Df_{s'}(c_j(s'))|\bigr)
   +\log\frac{|J_s^{(n)}(c)|}{|J_{s'}^{(n)}(c)|}.
\]
The last term is at most $\log(C_J/\eps_1)$. On each closed branch
domain, $(s,x)\to\log|Df_{*,s}(x)|$ is Lipschitz with some constant
$K$, and $c_j(s)$, $c_j(s')$ lie in the same branch domain. By (b) and
(a), $|c_j(s)-c_j(s')|\leqslant C_\partial\lambda^{-(n-j)}|c_n(s)-c_n(s')|\leqslant
C_\partial\lambda^{-(n-j)}$, and $(n-1)|s-s'|\leqslant n\eps_1^{-1}\lambda^{-(n-1)}$ is
bounded uniformly in $n$. Summing over $j$, we obtain 
\[
  \Bigl|\log\frac{|\partial_sc_n(s)|}{|\partial_sc_n(s')|}\Bigr|
  \leqslant\log\frac{C_J}{\eps_1}+\frac{K C_\partial}{\lambda-1}+\frac{K\lambda^2}{\eps_1(\lambda-1)^2},
\]
so (c) holds with
\[
  C_d=\frac{C_J}{\eps_1}\exp\Bigl(\frac{K C_\partial}{\lambda-1}+\frac{K\lambda^2}{\eps_1(\lambda-1)^2}\Bigr).
\]
which is finite since $\lambda>1$.
\end{proof}

\begin{remark}
A bound like Lemma~\ref{lem:pardist}(c) cannot hold for $n<n_0$, since
$\partial_sc_n$ may vanish inside a window. Note also that (b) is a
pointwise statement, which does not use any a priori distortion bound.
This is what makes the proof of (c) non-circular.
\end{remark}

\subsection{Polynomial recurrence}
The main result of this subsection is Proposition~\ref{prop:recurrence},
stating that, for almost every parameter in a transversal interval, the
critical orbit does not approach the critical point faster than
polynomially.

In this  subsection, $I$ is a transversal interval, with constants
$\eps_I$, $n_0$, and we write $\eps_1=\eps_I$.

\begin{proposition}\label{prop:recurrence}
Let $I$ be a transversal interval and $p>1$. For almost every $t\in I$
there is $j_0=j_0(t,p)$ such that
\begin{equation}\label{eq:recurrence}
  |c_j(t)-c|>j^{-p}\qquad\text{for all } j\geqslant j_0 .
\end{equation}
\end{proposition}
\begin{proof}
Put $\kappa=C_J/\eps_1$ and choose $k_0\geqslant n_0$ so
large that
\begin{equation}\label{eq:theta-rec}
  \vartheta \eqdef (1+C_d)\,\kappa\,\lambda^{-k_0}<1,
\end{equation}
in particular $\kappa\lambda^{-k_0}<1$. The set $P=\{t\in I:\
c_k(t)=c\ \text{for some }1\leqslant k\leqslant k_0\}$ is closed, since each
$t\to c_k(t)$ is continuous, and it is null by
Lemma~\ref{lem:transv}(b). Hence $I\setminus P$ is a countable union of
compact intervals. A compact subinterval $I'\subseteq I$ is again
transversal, with the same $\eps_I$ and $n_0$ (its windows are the
connected components of the intersections of the windows of $I$ with
$I'$), so Lemma~\ref{lem:pardist} holds on $I'$ with the same constants,
and $k_0$, $\vartheta$ do not change. It therefore suffices to prove the
proposition for almost every $t$ in a fixed compact interval
$I'\subseteq I\setminus P$, which we rename $I$. Put
\begin{equation}\label{eq:rj}
  \delta_0=\min_{1\leqslant k\leqslant k_0}\ \min_{t\in I}|c_k(t)-c|>0,
  \qquad\tilde\delta=\frac{\delta_0}{4\Lambda^{k_0}},
  \qquad V_0=\sup_{s,x}|v_s(x)| ,
\end{equation}
where $\Lambda=\sup_{t,x,*}|Df_{*,t}(x)|$.

From now on all windows are windows in $I$. A window of order $n$ is
contained in a window of order $n-1$, so for $n\geqslant n_0$
Lemma~\ref{lem:pardist}(a),(c) apply to $c_n$ on every window $w$ of
order $n$: $c_n$ is strictly monotone on $w$, $\Leb(w)\leqslant
\eps_1^{-1}\lambda^{-(n-1)}$, and $\sup_w|\partial_sc_n|\leqslant
C_d\inf_w|\partial_sc_n|$. For $n\geqslant k_0$ and $t\in I$, let $w_n(t)$ be a window of order $n$
containing $t$ (unique except at finitely many $t$), and consider
\[
  Z_n=\sup_{0<\varepsilon\leqslant1}\frac{\Leb\{t\in I:\ d_n(t)<\varepsilon\}}{\varepsilon}
  \quad    \mbox{where}  \quad  d_n(t)=\dist\bigl(c_n(t),\partial c_n(w_n(t))\bigr).
\]

The proof rests on the following uniform bound.

\begin{lemma}\label{l:IA} There are constants  $\bar n\geqslant k_0$ and
$Z_*$ such that for every $n\geqslant\bar n$
it holds $Z_n \leqslant Z_*$. In particular, $
\Leb\{t\in I:\ d_n(t)<\varepsilon\}\leqslant Z_*\,\varepsilon$ for every $n\geqslant\bar n$
and $0<\varepsilon\leqslant1$.

\end{lemma} 
\medskip
Lemma \ref{l:IA} implies Proposition~\ref{prop:recurrence}. Indeed, let $n\geqslant\max\{\bar n,2\}$, so
that $2n^{-p}\leqslant1$. By \eqref{eq:dn-c} below and Lemma \ref{l:IA},
\[
  \Leb\{t\in I:\ |c_n(t)-c|\leqslant n^{-p}\}
  \leqslant\Leb\{t\in I:\ d_n(t)<2n^{-p}\}\leqslant2Z_*\,n^{-p}.
\]
Since $p>1$, the right-hand side is summable, and the Borel--Cantelli
lemma gives, for almost every $t\in I$, an index $j_0(t,p)$ such that
$|c_j(t)-c|>j^{-p}$ for all $j\geqslant j_0$, as in \eqref{eq:recurrence}.

It remains to prove Lemma~\ref{l:IA}. For that, we first establish some properties of windows.

On $w_n(t)$ the point $c_n$ stays in one closed branch domain, so
$c\notin\operatorname{int}c_n(w_n(t))$ and
\begin{equation}\label{eq:dn-c}
  |c_n(t)-c|\geqslant d_n(t).
\end{equation}
For a window $w$ of order $n$, a \emph{new cut point} of $w$ is a
parameter $s^*\in\operatorname{int}w$ such that $c_j(s^*)=c$ for some
$n<j\leqslant n+k_0$. Let $N(w)$ be the number of new cut points of $w$.

The next claim is combinatorial: it bounds the number of windows of order $n+1$ and $n+k_0$ inside a window $w$ of order $n$, and shows that the endpoints of the latter are endpoints or new cut points of $w$.

\begin{cl}[counting windows]\label{cl:counting} Let $n\geqslant k_0$ and
let $w$ be a window of order $n$.
\begin{enumerate}
\item[\rm{(a)}] $w$ contains at most two windows of order $n+1$. Hence $I$
  contains at most $2^{n-k_0}$ windows of order $n$, $w$ contains at
  most $2^{k_0}$ windows of order $n+k_0$, and $Z_n<\infty$.
\item[\rm{(b)}] Every endpoint of a window of order $n+k_0$ contained in $w$ is an
  endpoint of $w$ or a new cut point of $w$, every new cut point of $w$
  is an endpoint of a window of order $n+k_0$, and $N(w)\leqslant2^{k_0}-1$.
\end{enumerate}
\end{cl}

\begin{proof} (a) Since $c_k\ne c$ on $I$ for
$k\leqslant k_0$, each $c_k$, $k\leqslant k_0$, stays on one side of $c$, and $I$ is
the only window of order $k_0$. Since $n+1\geqslant n_0$, $c_{n+1}$ is
strictly monotone on $w$ by Lemma~\ref{lem:pardist}(a), so
$c_{n+1}(s)=c$ for at most one $s\in w$ and $w$ contains at most two
windows of order $n+1$. The two counts follow by induction. On each
window $w$ of order $n$, the set $\{s\in w:\ d_n(s)<\varepsilon\}$ is the
preimage under the monotone map $c_n|_w$ of at most two intervals of
length $\varepsilon$, so its measure is at most
$2\varepsilon/\inf_w|\partial_sc_n|\leqslant2\eps_1^{-1}\lambda^{-(n-1)}\varepsilon$.
Summing over the windows gives $Z_n\leqslant2^{n-k_0+1}\eps_1^{-1}
\lambda^{-(n-1)}<\infty$.

(b) If $e\in\operatorname{int}w$ is not a new cut point, then $c_j(e)\ne
c$ for $n<j\leqslant n+k_0$, so each such $c_j$ stays on one side of $c$ near
$e$. By the definition of windows, this shows that a
neighbourhood of $e$ lies in a single window of order $n+k_0$, and $e$
is not an endpoint of one. Conversely, let $s^*$ be a new cut point and
let $j$ be the least index in $(n,n+k_0]$ with $c_j(s^*)=c$. The same
argument shows that a neighbourhood $U$ of $s^*$ lies in a window of
order $j-1$, on which $c_j$ is strictly monotone
(Lemma~\ref{lem:pardist}(a), $j\geqslant n_0$). Thus $c_j-c$ changes sign at
$s^*$, so $s^*$ is not an interior point of a window of order $j$, nor
of one of order $n+k_0$. The windows of order $n+k_0$ in $w$ cover $w$
and overlap only at endpoints, so by (a) they have at most $2^{k_0}-1$
endpoints in $\operatorname{int}w$, and $N(w)\leqslant2^{k_0}-1$.
\end{proof}

By bounded distortion of $c_n$ on a window (see Lemma~\ref{lem:pardist}(c)), parameters whose image is close to a given point of $c_n(w)$ are, up to the factor $C_d$, no more abundant than those whose image is close to the boundary of $c_n(w)$.

\begin{cl}[comparison]\label{cl:comparison} Let $n\geqslant k_0$,
let $w$ be a window of order $n$. For every $y\in c_n(w)$ and
$r>0$,
\begin{equation}\label{eq:compare}
  \Leb\{s\in w:\ |c_n(s)-y|<r\}\leqslant C_d\,\Leb\{s\in w:\ d_n(s)<r\}.
\end{equation}
\end{cl}

\begin{proof}  If $\Leb(c_n(w))\leqslant2r$, every point of $c_n(w)$
except possibly its midpoint is at distance $<r$ from $\partial c_n(w)$, so
the right-hand side is $C_d\Leb(w)$, which bounds the left-hand side.
Otherwise $\{y'\in c_n(w):\ \dist(y',\partial c_n(w))<r\}$ consists of two
intervals of length $r$, so the right-hand side is at least
$C_d\cdot2r/\sup_w|\partial_sc_n|$, while the left-hand side is at most
$2r/\inf_w|\partial_sc_n|$. Now use Lemma~\ref{lem:pardist}(c).
\end{proof}

We recall the constants $\delta_0$, $\tilde\delta$ and $V_0$ as in~\eqref{eq:rj}. Let $n_*$ be the least integer $n_*\geqslant k_0$ such that
$k_0V_0\eps_1^{-1}\lambda^{-(n_*-1)}\leqslant\tilde\delta$. It depends on the
family, on $k_0$ and, through $\tilde\delta$, on $I$. Put $\bar
n=n_*$. We call a window $w$ of order $n$ \emph{short} if
$\Leb(c_n(w))<\tilde\delta$ and \emph{long} otherwise.

The next claim shows that the images of a short window remain small during the following $k_0$ iterates, so that the window is cut at most once in that time.

\begin{cl}[short windows]\label{cl:short} Let $n\geqslant\bar
n$ and let $w$ be a short window of order $n$. Then
$\operatorname{diam}c_i(w)\leqslant\delta_0/2$ for $n\leqslant i\leqslant n+k_0$, and
$N(w)\leqslant1$.
\end{cl}

\begin{proof} We recall $\Lambda$ as in~\eqref{eq:Lambda}. Since $f_s$ is $\Lambda$-Lipschitz on
$[0,1]$ (the two branches agree at $c$) and $|f_s(x)-f_{s'}(x)|\leqslant
V_0|s-s'|$, we have $|c_{i+1}(s)-c_{i+1}(s')|\leqslant\Lambda|c_i(s)-c_i(s')|
+V_0|s-s'|$ for $s,s'\in w$. Iterating from $i=n$, and using $\Lambda\geqslant1$
and $\Leb(w)\leqslant\eps_1^{-1}\lambda^{-(n-1)}$, it holds
\[
  \operatorname{diam}c_i(w)\leqslant\Lambda^{k_0}\bigl(\Leb(c_n(w))+k_0V_0\Leb(w)\bigr)
  <\Lambda^{k_0}\cdot2\tilde\delta=\delta_0/2
  \qquad(n\leqslant i\leqslant n+k_0).
\]
Now let $s^*$ be a new cut point, with $c_j(s^*)=c$, $n<j\leqslant n+k_0$. For
$j<i\leqslant n+k_0$ we have $c_i(s^*)=c_{i-j}(s^*)$ with $1\leqslant i-j\leqslant k_0$, so
$|c_i(s^*)-c|\geqslant\delta_0$, and by the diameter bound $c_i(s)\ne c$ for
all $s\in w$. Hence every new cut point of $w$ has the same index $j$,
namely the largest index in $(n,n+k_0]$ at which some $c_i$ vanishes
on $w$. If there were two of them, $s^*<s^{**}$, then no $c_i$ with
$i<j$ would vanish on $[s^*,s^{**}]$ (for $i\leqslant n$ by the definition of
$w$, for $n<i<j$ by what we just proved), so $[s^*,s^{**}]$ would lie in
a window of order $j-1$, on which $c_j$ is strictly monotone by
Lemma~\ref{lem:pardist}(a), which contradicts
$c_j(s^*)=c_j(s^{**})=c$. Hence $N(w)\leqslant1$.
\end{proof}

The next result pulls closeness to the boundary back from order $n+k_0$ to order $n$: by the expansion along $k_0$ iterates, such a parameter is $r$-close either to $\partial c_n(w)$ or to a new cut point.

\begin{cl}[pulling back the boundary]\label{cl:pullback} Let $n\geqslant k_0$, let $w$ be a window of order $n$,
$0<\varepsilon\leqslant1$ and $r=\kappa\lambda^{-k_0}\varepsilon$. Let $w'\subseteq
w$ be a window of order $n+k_0$ and $t'\in w'$ for which 
$\dist\bigl(c_{n+k_0}(t'),\partial c_{n+k_0}(w')\bigr)<\varepsilon$. Then,
either 
\[
\dist\bigl(c_n(t'),\partial c_n(w)\bigr)<r \quad \mbox{or}\quad  t'\in
B(s^*):=\{s\in w:\ |c_n(s)-c_n(s^*)|<r\},
\]
for some new cut point $s^*$
of $w$.
\end{cl}

\begin{proof} Since $c_{n+k_0}$ is monotone on $w'$,
there is an endpoint $e$ of $w'$ with
$|c_{n+k_0}(t')-c_{n+k_0}(e)|<\varepsilon$. On $w'$, by \eqref{eq:dcn},
\eqref{eq:Jtail} and \eqref{eq:transv} (note $n+k_0\geqslant n_0$),
\[
  \Bigl|\frac{\partial_sc_{n+k_0}(s)}{\partial_sc_n(s)}\Bigr|
  =|Df_s^{k_0}(c_n(s))|\,\frac{|J_s^{(n+k_0)}(c)|}{|J_s^{(n)}(c)|}
  \geqslant\frac{\lambda^{k_0}\eps_1}{C_J}=\frac{\lambda^{k_0}}{\kappa}.
\]
Both $c_n$ and $c_{n+k_0}$ are monotone on $w'$, so integrating between
$e$ and $t'$ gives $|c_n(t')-c_n(e)|\leqslant\kappa\lambda^{-k_0}
|c_{n+k_0}(t')-c_{n+k_0}(e)|<r$. By Claim~\ref{cl:counting}(b), either $e$ is an
endpoint of $w$, and then $\dist(c_n(t'),\partial c_n(w))<r$, or $e$ is
a new cut point $s^*$ of $w$, and then $t'\in B(s^*)$.
\end{proof}

Combining the previous claims we obtain a linear recursion for $Z_n$ along steps of length $k_0$, with contraction factor $\vartheta<1$. Iterating it gives Lemma~\ref{l:IA}.

\begin{cl}[recursion]\label{cl:recursion} For every
$n\geqslant\bar n$,
\[
  Z_{n+k_0}\leqslant\vartheta Z_n+M,\qquad
  M=\frac{2^{k_0+1}C_d\,\kappa\,\Leb(I)}{\lambda^{k_0}\tilde\delta}.
\]
\end{cl}
\begin{proof} Fix $0<\varepsilon\leqslant1$ and put
$r=\kappa\lambda^{-k_0}\varepsilon$. Outside the finitely many endpoints
of windows of order $n$ and $n+k_0$, the windows $w_n(t)$,
$w_{n+k_0}(t)$ are unique and $w_{n+k_0}(t)\subseteq w_n(t)$, and these
points do not affect the measures below. Fix a window $w$ of order $n$. By Claim~\ref{cl:pullback},
\[
  \{t\in w:\ d_{n+k_0}(t)<\varepsilon\}\subseteq\{t\in w:\ d_n(t)<r\}
  \ \cup\bigcup_{s^*}B(s^*),
\]
the union being over the new cut points of $w$. If $w$ is short, then
$N(w)\leqslant1$ by Claim~\ref{cl:short}, and by \eqref{eq:compare} with $y=c_n(s^*)$,
\[
  \Leb\{t\in w:\ d_{n+k_0}(t)<\varepsilon\}\leqslant(1+C_d)\,
  \Leb\{t\in w:\ d_n(t)<r\}.
\]
If $w$ is long, then $\Leb(c_n(w))=\int_w|\partial_sc_n|\leqslant C_d\Leb(w)\inf_w
|\partial_sc_n|$ gives $\inf_w|\partial_sc_n|\geqslant\tilde\delta/(C_d\Leb(w))$,
so $\Leb B(s^*)\leqslant2rC_d\Leb(w)/\tilde\delta$. Since $N(w)<2^{k_0}$ by
Claim~\ref{cl:counting}(b),
\[
  \Leb\{t\in w:\ d_{n+k_0}(t)<\varepsilon\}\leqslant\Leb\{t\in w:\ d_n(t)<r\}
  +\frac{2^{k_0+1}C_d\,\kappa}{\lambda^{k_0}\tilde\delta}\,\varepsilon\,\Leb(w) .
\]
Summing over the windows of order $n$, which are disjoint up to
endpoints and cover $I$,
\[
  \Leb\{t\in I:\ d_{n+k_0}(t)<\varepsilon\}\leqslant(1+C_d)\,
  \Leb\{t\in I:\ d_n(t)<r\}+M\varepsilon .
\]
Since $r\leqslant\varepsilon\leqslant1$, the first term is at most
$(1+C_d)Z_nr=\vartheta Z_n\varepsilon$. Dividing by $\varepsilon$ and taking
the supremum over $\varepsilon\in(0,1]$ proves the claim.
\end{proof}

We are now ready to prove Lemma~\ref{l:IA}.

\begin{proof}[Proof of Lemma~\ref{l:IA}] Let $n\geqslant\bar n$ and write
$n=i+mk_0$ with $\bar n\leqslant i<\bar n+k_0$ and $m\geqslant0$. Put
\[
  Z_* \eqdef \max_{\bar n\leqslant i<\bar n+k_0}Z_i+\frac{M}{1-\vartheta}
\]
which is finite by Claim~\ref{cl:counting}(a) and \eqref{eq:theta-rec}.
 Iterating
Claim~\ref{cl:recursion}, it holds
$
  Z_n\leqslant\vartheta^mZ_i+M\sum_{l<m}\vartheta^l
  \leqslant Z_*.
$
\end{proof}
This completes the proof of Proposition~\ref{prop:recurrence}.
\end{proof}
\subsection{Good parameters}\label{sec:good}
 For $t\in[a,b]$, $N\geqslant 1$, and $\varphi\in C^\alpha$, we
 write
\[
  S_N(t)=\sum_{m=1}^N\hat\varphi_t(c_m(t)),\qquad
  \hat\varphi_t=\varphi-\int\varphi\,d\mu_t.
\]
We recall  the coefficient $\sigma_t(\varphi)$ as in~\eqref{e.coef}.
\begin{definition}\label{def:good}
We say that $t\in\cT(\varphi)$ is a \emph{good parameter} if
it satisfies conditions \ref{G1}--\ref{G5}
below:
\begin{enumerate}[label=\textup{(G\arabic*)}]
\item\label{G1} $c$ is not periodic under $f_t$, and $t$ is an interior
  point of a transversal interval,
\item\label{G2}  \eqref{eq:recurrence} holds at $t$ with $p=2$,
\item\label{G3} $c$ is typical for $\mu_t$: $\frac1N\sum_{j=1}^N
  \psi(c_j(t))\to\int\psi\,d\mu_t$ for every bounded function $\psi$ that is
  continuous except at finitely many points,
\item\label{G4} the law of the iterated logarithm holds along the
  postcritical orbit:
  \[
    \limsup_{N\to\infty}\frac{S_N(t)}{\sqrt{2N\log\log N}}
    =-\liminf_{N\to\infty}\frac{S_N(t)}{\sqrt{2N\log\log N}}
    =\sigma_t(\varphi),
  \]
\item\label{G5} 
the functions $\zeta^t_N\in C[0,1]$ (obtained by linear
  interpolation in each interval $[j/N,(j+1)/N]$, $j=0,\dots,N-1$) defined by
  \[
    u\to \zeta^t_N(u)\eqdef \frac{S_{\lfloor Nu\rfloor}(t)}{\sigma_t(\varphi)
    \sqrt{2N\log\log N}},
  \]
  form a relatively compact sequence in $C[0,1]$ whose set of limit
  points is $\cK$ as in~\eqref{eq:K}.
\end{enumerate}
\end{definition}

\begin{proposition}\label{prop:good}
Almost every $t\in\cT(\varphi)$ is a good parameter.
\end{proposition}

\begin{proof}
By Lemma~\ref{lem:transv}, almost every $t\in\cT(\varphi)$ is a
non-periodic interior point of a transversal interval, and, since a
subinterval of a transversal interval is transversal, the transversal
intervals can be taken with rational endpoints. So \ref{G1} holds a.e.,
and Proposition~\ref{prop:recurrence}, applied to countably many
transversal intervals, gives \ref{G2}.

Let $t_0\in\cT(\varphi)$ satisfy \ref{G1}. Then $f_{t_0}$ is mixing,
$c$ is not periodic under $f_{t_0}$, the family is transversal at $t_0$
in the sense of \cite[(4)]{Sch15} (by \eqref{eq:dcn} and
\eqref{eq:transv}), the family is $C^{1+\alpha}$, $\varphi$ is H\"older and
$\sigma_{t_0}(\varphi)>0$\footnote{\label{fn:Sch}In \cite{Sch11,Sch15} it is assumed that the maps fix both endpoints, i.e., $f_t(0)=f_t(1)=0$ in our notation. This
is no restriction: since $I_t\subseteq(\eta,1-\eta)$ for some $\eta>0$
independent of $t$, one can modify $f_t$ outside $[\eta,1-\eta]$ so that
$f_t(0)=f_t(1)=0$, keeping \ref{H1}--\ref{H3}, without changing the
postcritical orbit, $\mu_t$, $\sigma_t(\varphi)$ or \eqref{eq:transv}.}. Therefore there is $\eps>0$ such that, for
almost every $t\in[t_0,t_0+\eps]$: $c$ is typical for $\mu_t$
\cite{Sch11} (see also \cite[Section~1]{Sch15}), the law of the iterated
logarithm \ref{G4} holds \cite[Theorem~1.1]{Sch15}, applied to $\varphi$ and
to $-\varphi$, and \ref{G5} holds, as we now explain. Let $\xi_i(s)=
\hat\varphi_s(c_i(s))/\sigma_s(\varphi)$, $s\in[t_0,t_0+\eps]$. By
\cite[Theorem~1.3]{Sch15}, the process $(\xi_i)_{i\geqslant1}$, defined on
$[t_0,t_0+\eps]$ with normalized Lebesgue measure, satisfies the almost
sure invariance principle: on a possibly richer probability space there
are a sequence $(\eta_i)$ with the same distribution as $(\xi_i)$ and a
standard Brownian motion $W$ such that
$\bigl|\sum_{i\leqslant N}\eta_i-W(N)\bigr|=O(N^{\gamma})$ almost surely, for
some $\gamma<1/2$. By Strassen's theorem for $W$ \cite{St64}, the
interpolated and rescaled partial sums of $(\eta_i)$ satisfy the
conclusion of \ref{G5} almost surely, because the error is
$o(\sqrt{N\log\log N})$ uniformly on $[0,1]$. The event in \ref{G5} is
measurable with respect to the sequence (it is determined by countably
many conditions on finitely many coordinates, since $C[0,1]$ is
separable), so it has the same probability for $(\xi_i)$ as for
$(\eta_i)$, namely one. This is \ref{G5} for almost every
$t\in[t_0,t_0+\eps]$. The typicality in \cite{Sch11} is stated for
continuous $\psi$, but it extends to the functions in \ref{G3} by
approximating them from above and below by continuous functions.

Lemma~\ref{lem:local} now shows that \ref{G3}--\ref{G5} hold for almost
every $t\in\cT(\varphi)$.
\end{proof}

\begin{remark}
Lemma~\ref{lem:transv} and Proposition~\ref{prop:good} show that the
assumptions of density of the postcritical orbit and of uniform
transversality, which are often made in this context, are not needed:
for almost every parameter, they follow from $J_t(c)\ne0$, in
the local form used in the proofs.
\end{remark}

We record two consequences of good parameters. Fix a good parameter
$t$. For $h>0$, let $n_2=n_2(h)$ be the smallest integer such that
\begin{equation}\label{eq:n2}
  |Df_t^{n_2}(c^\pm)|\,h\geqslant1,
\end{equation}
where $|Df_t^{n}(c^\pm)|$ denotes the smaller of the two one-sided
derivatives of $f_t^n$ at $c$.

We recall the constants  $\lambda$ in~\ref{H2}, $\Lambda$ in~\eqref{eq:Lambda}  and $\chi_t$ in~\eqref{eq:DS}. 

\begin{lemma}\label{lem:n2}
Let $h>0$. When $h$ goes to $0$, the following is true:
\begin{itemize}
\item[\rm{(a)}] $n_2(h)$ is nondecreasing, increases by steps of
one and takes every sufficiently large integer value,
\item[\rm{(b)}] 
$|\log h|/\log\Lambda\leqslant n_2(h)\leqslant|\log h|/\log\lambda+1$,
\item[\rm{(c)}]  at every
good parameter $t$,
\[
  \lim_{h\to 0}\frac{n_2(h)}{|\log h|}=\frac1{\chi_t}
  \qquad   \mbox{and}   \qquad
  \lim_{h\to0}\frac{\log\log n_2(h)}{\log\log|\log h|}=1 .
\]
\end{itemize}
\end{lemma}

\begin{proof}
(a) The sequence $|Df^n_t(c^\pm)|$ is strictly increasing with
successive ratios in $[\lambda,\Lambda]$, and the threshold $1/h$ moves
continuously. (b) follows from $\Lambda^{n_2}\geqslant|Df_t^{n_2}(c^\pm)|\geqslant
1/h>|Df_t^{n_2-1}(c^\pm)|\geqslant\lambda^{n_2-1}$. (c) The function
$\log|Df_t|$ is bounded and continuous off $c$, and $\mu_t(\{c\})=0$,
so by \ref{G3}, $\frac1N\log|Df_t^N(c_1(t))|\to\chi_t$. Since
$\log|Df_t^{n_2}(c^\pm)|=|\log h|+O(1)$, the claim follows.
\end{proof}

We recall the constants $C_{\rm tail}$ and $C_J$ as in~\eqref{eq:Jtail}.
For $h>0$, we consider the interval
\begin{equation}\label{eq:Interc}
  \bI=[c-C_*h,\,c+C_*h],\quad C_*:=1+(C_{\rm tail}+C_J)\Bigl(
  \frac{1}{\min_sDf_{L,s}(c)}+\frac{1}{\min_s|Df_{R,s}(c)|}\Bigr).
\end{equation}

The interval $\bI$ is a neighbourhood of the turning point $c$ of size comparable to $h$. Heuristically, a parameter change of order $h$ moves the critical orbit, and hence the jumps of the invariant density, by $O(h)$. Pulled back through the two branches at $c$, whose slopes are bounded below by $\min_s Df_{L,s}(c)$ and $\min_s|Df_{R,s}(c)|$, this displacement stays within distance $C_*h$ of $c$. Thus $\bI$ is the region where the effect of the perturbation is concentrated, and outside it the comparison is governed by the regular part of the density. The constant $C_*$ only records how much the orbit moves (through $C_{\rm tail}$ and $C_J$) and how strongly the branches expand near $c$.

\begin{lemma}\label{lem:density}
Let $t$ be a good parameter. There is $\beta>0$ such that, for $h$
small and $s\in\{t,t+h\}$, it holds
\[
\sup\{|\rho_s(z)-\rho_s(c)|:z\in\bI \}=O(h^\beta)
  \qquad\text{and}\qquad\lim_{h\to 0}\rho_{t+h}(c)=\rho_t(c).
\]
\end{lemma}

\begin{proof}
The second limit follows from Lemma~\ref{lem:contc}. For the first, use the decomposition of Lemma~\ref{lem:decomp}. The regular part contributes $|\rho^{\rm reg}_s(z)-\rho^{\rm reg}_s(c)|\leqslant LC_*h$. The saltus part contributes at most $2\sum\{|\beta_k(s)|:\ c_k(s)\in\bI\}$. For $s=t$, $c_k(t)\in\bI$ forces, by \ref{G1} and \ref{G2}, $k\geqslant(C_*h)^{-1/2}$ for $h$ small, and by \eqref{eq:tail} the contribution is $O(\theta^{(C_*h)^{-1/2}})=O(h)$. For $s=t+h$: since $f_s$ is $\Lambda$-Lipschitz and $|f_s(x)-f_{s'}(x)|\leqslant V_0|s-s'|$, with $V_0=\sup_{s,x}|v_s(x)|$, we have $|c_{i+1}(t+h)-c_{i+1}(t)|\leqslant\Lambda|c_i(t+h)-c_i(t)|+V_0h$, hence $|c_k(t+h)-c_k(t)|\leqslant V_0\Lambda^kh/(\Lambda-1)$. Thus $c_k(t+h)\in\bI$ forces $\min\{\delta_t,k^{-2}\}\leqslant C_*h+V_0(\Lambda-1)^{-1}\Lambda^kh$, where $\delta_t=\min_{k<j_0}|c_k(t)-c|>0$. This fails for $k\leqslant a|\log h|$ if $a<1/\log\Lambda$ and $h$ is small. By \eqref{eq:tail}, the contribution is $O(\theta^{a|\log h|})=O(h^{a|\log\theta|})$. Take $\beta=\min\{1,a|\log\theta|\}$.
\end{proof}

\section{Shadowable points}\label{sec:shadow}
The increment $\Gamma(t+h)-\Gamma(t)$ compares the time averages of
$\varphi$ along the dynamics of $f_{t+h}$ and of $f_t$. The idea of this
section is to make this comparison orbit by orbit. Most points $x$ have a
partner $y$ whose $f_t$-orbit follows the $f_{t+h}$-orbit of $x$ for a
number of steps of order $|\log h|$. Then the increment is governed by
how this pairing distorts Lebesgue measure. The points where the pairing
breaks down are those whose orbits come close to the critical point $c$,
and we show that they form a small set.

Throughout this section, $\varphi\in C^\alpha$, $t$ is a good parameter and
$h$ is small. Replacing $\varphi$ by $\hat\varphi_t$ changes neither
$\Gamma(t+h)-\Gamma(t)$ nor $\sigma_t(\varphi)$, so we assume
$\int\varphi\,d\mu_t=0$.

\begin{figure}[h]
\begin{overpic}[scale=.6,
]{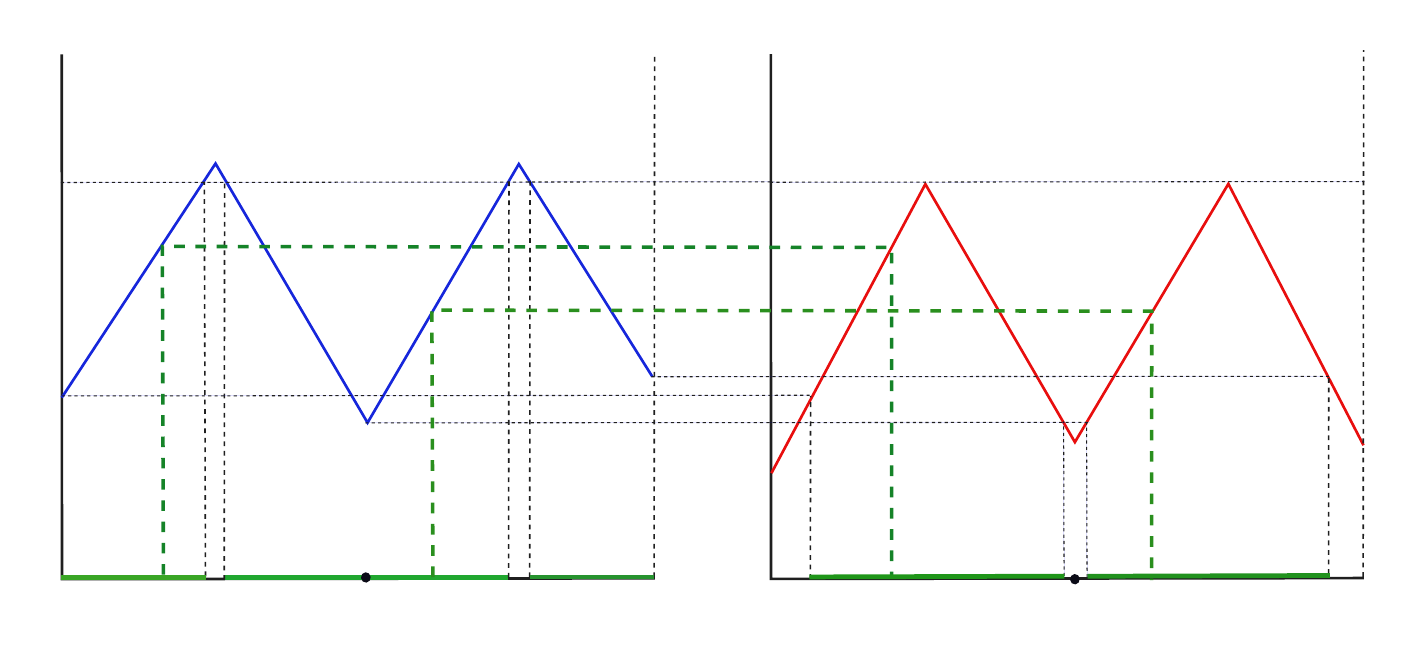}
	        \put(7,35){\Large \textcolor{blue}{$f^2_{t+h}$}}
	             \put(59,35){\Large \textcolor{red}{$f^2_{t}$}}
			   \put(25.1,2){$c$}
			    \put(75.2,2){$c$}
			   \put(10.6,2){$x$}
			    \put(60.5,2){$y_2(x)$}
			   \put(30,2){$x'$}
			    \put(79.5,2){$y_2(x')$}
			       \put(18,7){\large \textcolor{OliveGreen}{$A_{h,2}$}}
			     \put(67,7){\large \textcolor{OliveGreen}{$B_{h,2}$}}
                 \end{overpic}
		\vspace{-.2cm}
		\caption{The change of variables $x\to y_n(x)$ and the sets $A_{h,n}$, $B_{h,n}$ for $n=2$.}
		\label{fig:Dolgo}
\end{figure}

For $\theta$ and $\lambda$ as in~\eqref{eq:gap} and~\ref{H2}, fix an integer
$K_0\geqslant\max\{2/|\log\theta|,\,2/\log\lambda\}$ and, for $h>0$, set
$$n=n(h)=K_0\lfloor|\log h|\rfloor.
$$
 Then $\theta^n=O(h^2)$ and, by \eqref{eq:approx},
\begin{equation}\label{eq:4.1}
\Gamma(t+h)-\Gamma(t)=\int\varphi(f^n_{t+h}(x))\,dx-\int\varphi(f^n_t(x))\,dx+O(h^2).
\end{equation}
Precisely, we pair each $x$ with a point $y=y_n(x)$ having the same $n$-itinerary
under $f_t$ as $x$ under $f_{t+h}$ and with $f^n_{t+h}(x)=f^n_t(y)$. After the
change of variables $x\to y_n(x)$, the two integrands in \eqref{eq:4.1} coincide (see Figure~\ref{fig:Dolgo}).

Points $x$ admitting such a partner are called shadowable. We show that the
set $A_{h,n}$ of shadowable points and the set $B_{h,n}$ of their partners
cover $[0,1]$ up to preimages of small intervals around $c$ and a set of
measure $O(h)$ (Lemma~\ref{lem:complement}), and we compute the Jacobian of the pairing
$A_{h,n}\to B_{h,n}$. This motivates the following definition.

\begin{definition}
For $s\in[a,b]$, the \emph{$(n,s)$-itinerary} of $x\in[0,1]$ is
$\omega_{n,s}(x)=(\omega_0,\dots,\omega_n)\in\{L,R\}^{n+1}$, where
$\omega_i=L$ if $f_s^i(x)\leqslant c$ and $\omega_i=R$ otherwise.

We write $x\sim_{n,h} y$ if
\[
  \omega_{n,t+h}(x)=\omega_{n,t}(y)\qquad\text{and}\qquad
  f_{t+h}^n(x)=f_t^n(y),
\]
Note that  ``$\sim_{n,h}$'' depends on the good
parameter $t$, which is fixed and omitted from the notation.
Let (Figure~\ref{fig:Dolgo})
\[
  A_{h,n}=\{x \in  [0,1]\colon  \exists  \, \, y  \, \, \mbox{such that $x\sim_{n,h}y$} \},\quad
  B_{h,n}=\{y  \in  [0,1]\colon
 \exists  \, \, x  \, \, \mbox{such that $x\sim_{n,h}y$}
  \}.
\]
For $x\in A_{h,n}$, the point $y=y_n(x)$ with $x\sim_{n,h} y$ is unique,
since $f_t^n$ is injective on the set of points with a given
$(n,t)$-itinerary, see Figure~\ref{fig:Dolgo}.
\end{definition}

For $k\geqslant1$ and an arbitrary $x$ with $f_t^j(x)\ne c$ for $1\leqslant j<k$, let
\[
  \cJ_k(x)=-\sum_{j=0}^{k-1}\frac{v_t(f_t^j(x))}{Df_t^j(f_t(x))} .
\]
Thus $\cJ_k(c)=-J_t^{(k)}(c)\to-J_t(c)$, and by \ref{G1} and
\eqref{eq:transv}, $\eps_1\leqslant|\cJ_k(c)|\leqslant C_J$ for $k\geqslant n_0$.

\subsection{Pullback chains}
In order to define pullback chains, we
extend, for every $s\in[a,b]$, $f_{L,s}$ to $[-\eps,c+\eps]$ and $f_{R,s}$ to
$[c-\eps,1+\eps]$, strictly monotone in $x$ and $C^{2,1}$ in $(s,x)$, so that \ref{H1} and \ref{H2} still hold with
$\lambda$ replaced by some $\lambda'\in(\sqrt2,\lambda)$. In Lemma~\ref{lem:chain-est} and its proof, $\lambda$ is to be read as
$\lambda'$, which only affects the constants $C_{\rm ch}$ and $\gamma$.
The sets $A_{h,n}$ and $B_{h,n}$ involve only $f_t$ and
$f_{t+h}$ on $[0,1]$, so they do not depend on this choice.

\begin{definition}[Pullback chain]
Fix $x\in[0,1]$, let $u_k=f_{t+h}^k(x)$, $0\leqslant k\leqslant n$, let
$(\omega_k)=\omega_{n,t+h}(x)$, and define the \emph{pullback chain} of $x$ by
\[
  z_n=u_n,\qquad z_k=f_{\omega_k,t}^{-1}(z_{k+1}),\quad k=n-1,\dots,0 .
\]
\end{definition}
We show in Lemma~\ref{lem:chain-est} that, for $h$ small, the chain is defined for all $0\leqslant k\leqslant n$.

\begin{lemma}\label{lem:chain}
$x\in A_{h,n}$ if and only if $z_k$ and $u_k$ lie on the same side of $c$
(both in $[0,c]$ or both in $(c,1]$) for $0\leqslant k\leqslant n-1$.
In that case $y_n(x)=z_0$.
\end{lemma}

\begin{proof}
If $x\sim_{n,h}y$, then $f_t^n(y)=u_n=z_n$, and if $f_t^{k+1}(y)=z_{k+1}$, then
$f_{\omega_k,t}(f_t^k(y))=z_{k+1}$, so $f_t^k(y)=z_k$ by injectivity of the
branch. Hence $z_k=f_t^k(y)$ for all $k$, and the equality of itineraries
gives the side condition. Conversely, if the side condition holds, then
$z_0\in[0,1]$ and, inductively, $f_t(z_k)=f_{\omega_k,t}(z_k)=z_{k+1}$. Thus,
$f_t^k(z_0)=z_k$, $\omega_{n,t}(z_0)=\omega_{n,t+h}(x)$ (the last symbols agree
because $z_n=u_n$), and $x\sim_{n,h}z_0$.
\end{proof}

\begin{lemma}\label{lem:chain-est}
There are $h_0>0$, $C_{\rm ch}\geqslant1$ such that, for
every $n\geqslant1$, $h \in(0,h_0)$, and $x\in[0,1]$, it holds
\begin{enumerate}[label=\textup{(\roman*)}]
\item the pullback chain
of $x$ is defined for every $0\leqslant k\leqslant n$ and $\sup_{k\leqslant n}|z_k-u_k|\leqslant C_{\rm ch}h$,
\item for every $C'>0$ and $\gamma \in (0,\frac{\log\lambda}{\log\Lambda})$ there are $K=K(C',\gamma,t)$ and $h_1=h_1(C',\gamma,t)\in(0,h_0]$ such that, for $h\in(0,h_1)$, every $n\geqslant1$ and $0\leqslant k\leqslant n$, if $|z_k-c|\leqslant C'h$, then
  \begin{equation}\label{eq:window-formula}
    \Bigl|\,z_k-u_k+h\,\frac{\cJ_{n-k}(c)}{Df_{\omega_k,t}(c)}\Bigr|\leqslant Kh^{1+\gamma}.
  \end{equation}
\end{enumerate}
\end{lemma}

\begin{proof}
For (i), we argue by downward induction on $k$. Write $e_j=u_j-z_j$ if $z_j$
is defined, so $e_n=0$. Suppose $z_{j+1}$ is defined and
$|e_{j+1}|\leqslant C_{\rm ch}h$. For $h<h_0$ we have $C_{\rm ch}h<\eps$, so
$z_{j+1}$ lies in the range of the extended branch $f_{\omega_j,t}$ and
$z_j$ is defined. Since $f_{\omega_j,t}(z_j)=z_{j+1}$ and
$f_{\omega_j,t+h}(u_j)=u_{j+1}$, Taylor expansion of
$(s,z)\to f_{\omega_j,s}(z)$ at $(t,z_j)$ gives
\[
  e_{j+1}=Df_{\omega_j,t}(z_j)\,e_j+hv_t(z_j)+O(h^2+e_j^2+h|e_j|).
\]
Since $|Df_{\omega_j,t}|\geqslant\lambda$, this yields
$|e_j|\leqslant C_{\rm ch}h$ for a suitable $C_{\rm ch}$, which completes the induction and proves that the chain is
defined and satisfies (i). 

For (ii), we iterate  the last relation and we get
\begin{equation}\label{eq:ek}
  e_k=-h\sum_{j=k}^{n-1}
  \left(\frac{v_t(z_j)}{\prod_{l=k}^{j}Df_{\omega_l,t}(z_l)}
  \right)
  +O(h^2).
\end{equation}
Now assume $|z_k-c|\leqslant C'h$. For $0\leqslant i<m$, we compare the $j$-term of \eqref{eq:ek} with $j=k+i$ with
\[
  \frac{v_t(c_i(t))}{Df_{\omega_k,t}(c)\,Df_t^{i}(c_1(t))}.
\]
Note that the sum of these last terms over $0\leqslant i<m$ is $-\cJ_m(c)/Df_{\omega_k,t}(c)$.

Let $i_1=i_1(h)$ be the largest integer such that
\begin{equation}
\begin{split}
&(C_{\rm ch}+C'\Lambda^{i})h<\min\{\delta_t,\,i^{-2}\}\quad \mbox{for} \quad j_0\leqslant i\leqslant
i_1,\\
&(C_{\rm ch}+C'\Lambda^{i})h<\delta_t
\quad \mbox{for} \quad
1\leqslant i<j_0, 
\end{split}
\end{equation}
where $\delta_t=\min_{1\leqslant i<j_0}|c_i(t)-c|>0$ (see \ref{G1}).

By \ref{G2},
\[
  i_1\geqslant\frac{|\log h|-2\log|\log h|-K}{\log\Lambda}.
\]
We claim that $|z_{k+i}-c_i(t)|\leqslant C'\Lambda^ih$ and that $z_{k+i}$,
$u_{k+i}$ and $c_i(t)$ lie on the same side of $c$, for $1\leqslant i\leqslant
\min\{i_1,m\}$. For $i=0$ the bound holds by assumption. If it holds
for $i$, then $|c_i(t)-c|>(C_{\rm ch}+C'\Lambda^i)h$ (by \ref{G2} and the
definition of $i_1$), while $|z_{k+i}-c_i(t)|\leqslant C'\Lambda^ih$ and
$|u_{k+i}-z_{k+i}|\leqslant C_{\rm ch}h$, so the three points lie on the same side of
$c$, $\omega_{k+i}$ is the branch of $c_i(t)$, and
$|z_{k+i+1}-c_{i+1}(t)|=|f_{\omega_{k+i},t}(z_{k+i})-f_t(c_i(t))|\leqslant
\Lambda|z_{k+i}-c_i(t)|$. (For $i=0$ we use that the two branches agree
at $c$.)

For $i\leqslant\min\{i_1,m\}$ the branches agree, $\log|Df_{*,t}|$ and $v_t$
are Lipschitz, and $\Lambda^ih\leqslant1$, so the $i$-th terms differ by at
most $K\lambda^{-i}\sum_{l\leqslant i}|z_{k+l}-c_l(t)|\leqslant Kh(\Lambda/\lambda)^i$.
For $i>i_1$ both terms are bounded by $K\lambda^{-i}$. Hence the total
difference is at most
\[
Kh\Bigl(\frac{\Lambda}{\lambda}\Bigr)^{i_1}+K\lambda^{-i_1}
  =K\bigl(h\Lambda^{i_1}+1\bigr)\lambda^{-i_1}
  \leqslant K\bigl(1+\tfrac{1}{C'}\bigr)\lambda^{-i_1}
  \leqslant K' h^{\log\lambda/\log\Lambda}|\log h|^{2\log\lambda/\log\Lambda}
  =O(h^{\gamma}),
\]
for every $0<\gamma<\log\lambda/\log\Lambda$, where we used
$h\Lambda^{i_1}\leqslant1$. Substituting in \eqref{eq:ek} gives (ii).
\end{proof}
\begin{remark}
Lemma~\ref{lem:chain-est}(ii) is not uniform in $t$: near a parameter
at which $c$ is periodic, the chain and the postcritical orbit may use
different branches at an early time, and \eqref{eq:window-formula}
fails. This is why we fix a good parameter before starting the
phase-space analysis.
\end{remark}

\subsection{The complements of $A_{h,n}$ and $B_{h,n}$}
For $m\geqslant0$, consider the intervals $K_m$ and  $\tilde K_m$ 
\[
K_m=\left[ c+h\frac{\cJ_m(c)}{Df_{L,t}(c)},
  c+h\frac{\cJ_m(c)}{Df_{R,t}(c)}\right],\quad 
 \tilde K_m=\left[ c-h\frac{\cJ_m(c)}{Df_{L,t}(c)},
  c-h\frac{\cJ_m(c)}{Df_{R,t}(c)}\right]
\]
Since $Df_{L,t}(c)>0>Df_{R,t}(c)$, both
contain $c$, both are contained in $\bI$, and
$\Leb(K_m)=\Leb(\tilde K_m)=h|\cJ_m(c)|\fD_t$.

\begin{definition}\label{def:E}
Let $E_{h,n}$ be the set of $x\in[0,1]$ whose pullback chain satisfies
$z_k\notin[0,1]$ for some $0\leqslant k\leqslant n$. The set $\tilde E_{h,n}$ is
defined in the same way, exchanging the roles of $f_t$ and $f_{t+h}$.
\end{definition}

Since the branches are monotone, $z_k<0$ (when $\omega_k=L$) is
equivalent to $z_{k+1}<f_{L,t}(0)$, and $z_k>1$ (when $\omega_k=R$) to
$z_{k+1}<f_{R,t}(1)$. So $E_{h,n}$ consists of the points whose chain leaves $[0,1]$ through
the lower end of the range of a branch. Exceeding the upper end
$c_1(t)$ does not take the chain out of $[0,1]$: it means precisely
that $z_k$ and $u_k$ lie on opposite sides of $c$.

Recall that $\max_sc_1(s)<1$ (cf. \ref{H4}).
\begin{lemma}\label{lem:E} For every $n\geqslant 1$
and $0<h<\frac{1-\max_sc_1(s)}{C_{\rm ch}}$, it holds $E_{h,n}\subseteq[0,C_{\rm ch}h]\cup[1-C_{\rm ch}h,1]$. In particular
$\Leb(E_{h,n})\leqslant2C_{\rm ch}h$. The same holds for $\tilde E_{h,n}$.
\end{lemma}

\begin{proof}
Let $x\in E_{h,n}$ and $z_k\notin[0,1]$. By
Lemma~\ref{lem:chain-est}(i), $|z_k-u_k|\leqslant C_{\rm ch}h$ and
$u_k\in[0,1]$, so $\min\{u_k,1-u_k\}\leqslant C_{\rm ch}h$, where
$u_k=f_{t+h}^k(x)$. We claim that, for every $s$ and $0<r<1-\max_sc_1(s)$,
$\min\{f_s(y),1-f_s(y)\}\leqslant r$ implies 
 $\min\{y,1-y\}\leqslant r/\lambda.$
First, $f_s(y)\leqslant c_1(s)<1-r$, so necessarily
$f_s(y)\leqslant r$. If $y\leqslant c$, then
$r\geqslant f_{L,s}(y)\geqslant f_{L,s}(0)+\lambda y\geqslant\lambda y$, and
if $y\geqslant c$, then
$r\geqslant f_{R,s}(y)\geqslant f_{R,s}(1)+\lambda(1-y)\geqslant\lambda(1-y)$.
This proves the claim. Applying it $k$ times with $s=t+h$ and
$r=C_{\rm ch}h\lambda^{-j}<1-\max_sc_1(s)$, $j=0,\dots,k-1$, we get
$\min\{x,1-x\}\leqslant C_{\rm ch}h\lambda^{-k}\leqslant C_{\rm ch}h$.
\end{proof}

\begin{remark}\label{rem:H4}
Assumption \ref{H4} cannot simply be dropped here. If $c_1(s)=1$ (for
instance for the tent map of slope $2$), then $f_s^{-1}([1-r,1])$ is an
interval of length $\asymp r$ around $c$, and $E_{h,n}$ may have
measure of order $nh\asymp h|\log h|$, which is larger than
$\omega(h)$.
\end{remark}

\begin{lemma}\label{lem:complement}
Let  $n\geqslant 1$ and $\gamma \in (0,\frac{\log\lambda}{\log\Lambda})$. 
For $0\leqslant m\leqslant n$, let $I_m=K_m$ if $\cJ_m(c)\leqslant0$ and
$I_m=\emptyset$ otherwise, and let $\tilde I_m=\tilde K_m$ if
$\cJ_m(c)\geqslant0$ and $\tilde I_m=\emptyset$ otherwise. Then:
\begin{enumerate}[label=\textup{(\alph*)}]
\item $\Leb([0,1]\setminus A_{h,n})=O(nh)$ and
  \[
    \Leb\Bigl(\bigl([0,1]\setminus A_{h,n}\bigr)\,\triangle\,
    \Bigl(\bigcup_{k=0}^nf_{t+h}^{-k}(I_{n-k})\cup E_{h,n}\Bigr)\Bigr)
    =O(nh^{1+\gamma}).
  \]
\item $\Leb([0,1]\setminus B_{h,n})=O(nh)$ and
  \[
    \Leb\Bigl(\bigl([0,1]\setminus B_{h,n}\bigr)\,\triangle\,
    \Bigl(\bigcup_{k=0}^nf_{t}^{-k}(\tilde I_{n-k})\cup \tilde E_{h,n}\Bigr)\Bigr)
    =O(nh^{1+\gamma}).
  \]
 
\end{enumerate}
\end{lemma}
\begin{proof}
(a) By Lemma~\ref{lem:chain}, $x\notin A_{h,n}$ if and only if, at some level $k\leqslant n-1$, either
$z_k\notin[0,1]$, in which case $x\in E_{h,n}$, or $z_k\in[0,1]$ lies on
the other side of $c$ from $u_k$ (a side mismatch). So it suffices to
describe the side mismatches.

Fix $k$ and let $m=n-k$. If $|u_k-c|>(C_{\rm ch}+1)h$, then $z_k$ and $u_k$
lie on the same side of $c$ by Lemma~\ref{lem:chain-est}(i). Otherwise
$|z_k-c|\leqslant(2C_{\rm ch}+1)h$ and \eqref{eq:window-formula} applies. If
$\omega_k=L$, i.e.\ $u_k\leqslant c$, a mismatch means $z_k>c$, i.e.,
$u_k>c+h\cJ_m(c)/Df_{L,t}(c)+O(h^{1+\gamma})$. This is a nonempty
condition precisely when $\cJ_m(c)<0$ (up to $O(h^{1+\gamma})$), and it
describes the part of $K_m$ to the left of $c$. If $\omega_k=R$, a
mismatch means $u_k\leqslant c+h\cJ_m(c)/Df_{R,t}(c)+O(h^{1+\gamma})$, which
for $\cJ_m(c)<0$ describes the part of $K_m$ to the right of $c$.
If $\cJ_m(c)>0$, then $h\cJ_m(c)/Df_{L,t}(c)>0>h\cJ_m(c)/Df_{R,t}(c)$, so in
both cases a mismatch forces $|u_k-c|\leqslant Kh^{1+\gamma}$: these $u_k$ lie in
the interval $[c-Kh^{1+\gamma},c+Kh^{1+\gamma}]$, which contains $c$ and has
length $O(h^{1+\gamma})$, and they are absorbed in the exceptional set. So
the set of $u_k$ producing a mismatch at level $k$ is $I_m$, up to
$O(h^{1+\gamma})$, and the corresponding set of $x$ is
$f_{t+h}^{-k}(I_m)$. Since $f_{t+h}^{-k}$ does not increase measure by
more than a factor $K$ (by \eqref{eq:gap}, $\cL^k_{t+h}1$ is bounded),
the exceptional sets have total measure $O(nh^{1+\gamma})$, and
\[
  \Leb([0,1]\setminus A_{h,n})\leqslant\sum_{k=0}^n\int_{I_{n-k}}\cL_{t+h}^k1\,dz
  +\Leb(E_{h,n})+O(nh^{1+\gamma})=O(nh).
\]
(b) Here only $t$ is a good parameter, so we indicate the changes.
For $y\in[0,1]$ let $u'_k=f_t^k(y)$, $(\omega'_k)=\omega_{n,t}(y)$, and
pull back with the branches of $f_{t+h}$: $z'_n=u'_n$,
$z'_k=f_{\omega'_k,t+h}^{-1}(z'_{k+1})$. As in Lemma~\ref{lem:chain},
$y\in B_{h,n}$ if and only if $z'_k,u'_k$ lie on the same side of $c$
for $k<n$. Expanding $f_{\omega'_j,t+h}(z'_j)$ at $(t,u'_j)$, the error
$e'_j=u'_j-z'_j$ satisfies the recursion of
Lemma~\ref{lem:chain-est} with $h$ replaced by $-h$ and with the
derivatives evaluated along the $f_t$-orbit $u'_j$. Since
$u'_{k+i}=f_t^i(u'_k)$ and $c_i(t)=f_t^i(c)$, the proof of
Lemma~\ref{lem:chain-est}(ii), which uses \ref{G1}--\ref{G2} only at
$t$, applies verbatim and gives
$z'_k=u'_k+h\cJ_m(c)/Df_{\omega'_k,t}(c)+O(h^{1+\gamma})$ when
$|u'_k-c|\leqslant C'h$. Hence the argument of (a) goes through with
$\cJ_m(c)$ replaced by $-\cJ_m(c)$, with $f_t$ instead of
$f_{t+h}$, and with Lemma~\ref{lem:E} applied with $s=t$.
\end{proof}

In particular, at each level $m$ the two-sided window around $c$
belongs to exactly one of the two complements, according to the sign
of $\cJ_m(c)$.

\begin{remark}
For tent maps, Lemma~\ref{lem:complement} can be verified directly. Take
$f_s(x)=s\min\{x,1-x\}$, $t=1.9$, $h=0.01$ and the level $m=1$, where
$\cJ_1(c)=-v_t(c)=-1/2$. The point $u=0.501$ has pullback
$z=1-\frac{t+h}{t}(1-u)\approx0.4984\leqslant c$: a side mismatch, so the
right half $(c,c+h/(2t)]$ of $K_1$ lies in the complement of
$A_{h,n}$. Since $Df_{L,t}\equiv t\equiv|Df_{R,t}|$, the windows are
symmetric around $c$, and $\Leb(K_m)=2h|\cJ_m(c)|/t$.
\end{remark}

\subsection{Change of variables}
By definition, $x\to y_n(x)$ is a bijection from $A_{h,n}$ onto
$B_{h,n}$. Let
\[
  R_{t,n}(y)=\sum_{k=0}^{n-1}\Biggl(\frac{v_t'(f_t^k(y))}{Df_t(f_t^k(y))}
  -\frac{v_t(f_t^k(y))}{Df_t(f_t^k(y))}\sum_{j=0}^{k}
  \frac{\Xi(f_t^j(y))}{Df_t^{k-j}(f_t^j(y))}\Biggr),
  \qquad\Xi\eqdef \frac{D^2f_t}{Df_t}.
\]

\begin{lemma}\label{lem:jacobian}
For $y\in B_{h,n}$, $\dfrac{dx}{dy}=1-hR_{t,n}(y)+O(h^2n^2)$.
\end{lemma}

\begin{proof}
On each set of points of $A_{h,n}$ with a common $(n,t+h)$-itinerary, $y_n$ is a
composition of $f_{t+h}^n$ with an inverse branch of $f_t^n$.
Differentiating $f_t^n(y_n(x))=f_{t+h}^n(x)$, we obtain 
\[
  \frac{dx}{dy}=\prod_{k=0}^{n-1}\frac{Df_t(z_k)}{Df_{t+h}(u_k)},
    \quad  \mbox{where}
   \quad z_k=f_t^k(y), \quad u_k=f_{t+h}^k(x),
\]
and both derivatives in each factor are taken along the same branch by
Lemma~\ref{lem:chain}. By \eqref{eq:ek}, $u_k-z_k=h\cJ_{n-k}(z_k)/
Df_t(z_k)+O(h^2)$, and since, by \ref{H1}, the first order partial
derivatives of $(s,x)\to Df_{*,s}(x)$ are Lipschitz (also for the
extended branches), Taylor expansion gives
\begin{align*}
Df_{t+h}(u_k)&=Df_t(z_k)+D^2f_t(z_k)(u_k-z_k)+hv_t'(z_k)+O(h^2+|u_k-z_k|^2)\\
&=Df_t(z_k)+D^2f_t(z_k)(u_k-z_k)+hv_t'(z_k)+O(h^2).
\end{align*}
Hence
\[
  \frac{Df_t(z_k)}{Df_{t+h}(u_k)}=1-hb_k+O(h^2),\qquad
  b_k=\frac{v_t'(z_k)}{Df_t(z_k)}+\frac{\Xi(z_k)\cJ_{n-k}(z_k)}{Df_t(z_k)},
\]
with $|b_k|\leqslant K$, and $dx/dy=1-h\sum_kb_k+O(h^2n^2)$. Expanding
$\cJ_{n-k}(z_k)$ and regrouping the double sum according to the index
$l=k+i$ that carries $v_t$, using
$Df_t^{l-j+1}(z_j)=Df_t^{l-j}(z_j)Df_t(z_l)$, gives
$\sum_kb_k=R_{t,n}(y)$.
\end{proof}

\section{Contribution of shadowable points}\label{sec:shadowable}
In this section, we show that the shadowable points contribute only $O(h)$ to $\Gamma(t+h)-\Gamma(t)$ (Proposition~\ref{prop:shadowable}). Hence, up to this error, the increment of $\Gamma$ is given by the integrals over the complements of $A_{h,n}$ and $B_{h,n}$ in~\eqref{eq:decomposition}, i.e., by the windows around $c$.

Since $|R_{t,n}|=O(n)$ and $\Leb([0,1]\setminus B_{h,n})=O(nh)$,
Lemma~\ref{lem:jacobian} gives
\[
  \int_{A_{h,n}}\varphi(f_{t+h}^n(x))\,dx=\int_{B_{h,n}}\varphi(f_t^n(y))\,dy
  -h\int_0^1\varphi(f_t^n(y))R_{t,n}(y)\,dy+O(h^2n^2),
\]
and together with \eqref{eq:4.1}, we obtain
\begin{multline}\label{eq:decomposition}
  \Gamma(t+h)-\Gamma(t)=-h\int_0^1\varphi(f_t^n(y))R_{t,n}(y)\,dy\\
  +\int_{[0,1]\setminus A_{h,n}}\varphi(f_{t+h}^n(x))\,dx
  -\int_{[0,1]\setminus B_{h,n}}\varphi(f_t^n(y))\,dy+O(h^2n^2).
\end{multline}

\begin{proposition}\label{prop:shadowable}
If $\int\varphi\,d\mu_t=0$, then $\int\varphi(f_t^n(y))R_{t,n}(y)\,dy$ is uniformly bounded in $n$.
\end{proposition}

\begin{proof}
By \eqref{eq:gap} and $\int\varphi\rho_tdx=0$, for every $\psi\in BV$ and
$i\geqslant0$,
\begin{equation}\label{eq:zero-mean}
  \Bigl|\int\varphi\,\cL_t^i\psi\,dw\Bigr|
  =  
    \Bigl|
  \int \varphi\,\Big(L_t^i\psi - \rho_t\!\int\psi\,dx\Big)\,dx
+ \Big(\int\psi\,dx\Big) \int\varphi\,\rho_t\,dx
  \Bigr|
  \leqslant K\theta^i\|\psi\|_{BV}\|\varphi\|_{\infty}.
\end{equation}
For the first terms of $R_{t,n}$, by duality,
\[
  \int\varphi(f_t^n(y))\frac{v_t'(f_t^k(y))}{Df_t(f_t^k(y))}\,dy
  =\int\varphi\,\cL_t^{n-k}(g_k)\,dw,\qquad g_k=\frac{v_t'}{Df_t}\cL_t^k1,
\]
and $\|g_k\|_{BV}\leqslant K$ uniformly in $k$, since $BV$ is a Banach algebra
and $v_t'/Df_t$ is $BV$ by \ref{H1}, because $v_t'=\partial_tDf_t$ has bounded variation and $Df_t$ is $C^1$ and bounded away from $0$ on each branch. By
\eqref{eq:zero-mean} these terms sum to at most $K\sup_k\|g_k\|_{BV}\|\varphi\|_{\infty}/(1-\theta)$. For the
second terms, fix $0\leqslant j\leqslant k\leqslant n-1$. Changing variables $z=f_t^j(y)$,
$w=f_t^{k-j}(z)$ (through $\cL^{k-j}_{t,1}$, by \eqref{eq:duality})
 and
$q=f_t^{n-k}(w)$,
\[
  \int\varphi(f_t^n(y))\frac{v_t(f_t^k(y))\,\Xi(f_t^j(y))}{Df_t(f_t^k(y))\,
  Df_t^{k-j}(f_t^j(y))}\,dy
  =\int\varphi\,\cL_t^{n-k}\Bigl(\frac{v_t}{Df_t}\,\cL_{t,1}^{k-j}
  \bigl(\Xi\,\cL_t^j1\bigr)\Bigr)dq .
\]
By \eqref{eq:zero-mean} and Lemma~\ref{lem:twisted} (note that $\Xi=D^2f_t/Df_t$ and $v_t/Df_t$ are $BV$ by \ref{H1}), this is
$O(\theta^{n-k}\bar\lambda^{-(k-j)})$, and the double sum is bounded.
\end{proof}

\begin{remark}
The zero mean assumption cannot be dropped: for $\varphi\equiv1$ the first
terms alone sum to $n\int(v_t'/Df_t)\,d\mu_t+O(1)$.
\end{remark}

\section{Estimates on the windows}\label{sec:windows}
This section contains the estimates needed to control the windows around $c$: the size of the images of $\bI$ before the first return time $n_1$, a lower bound for $n_1$, the overlaps of the preimages of $\bI$, the regularity of $\varphi$ along the postcritical orbit up to time $n_2$, and the smoothing of indicator functions by $\cL_s^{n_3}$ in $BV$ (Lemmas~\ref{lem:images}--\ref{lem:BV}).

We keep the good parameter $t$ fixed, and $h>0$ small, so that
$[t,t+h]$ lies in a transversal interval containing $t$. We recall the interval $U_h$ in~\eqref{eq:Interc} containing the critical point $c$.
Let
$n_1=n_1(h)$ be the smallest integer $j\geqslant1$ for which there is
$s\in[t,t+h]$ with $f_s^{j}(\bI)\cap\bI\ne\emptyset$. Since $c\in\bI$,
\begin{equation}\label{eq:noreturn}
  |c_j(s)-c|>C_*h\qquad\text{for } 1\leqslant j<n_1\quad \mbox{and} \quad  s\in[t,t+h].
\end{equation}
In particular, for $j<n_1$ the point $c_j(s)$ stays in a fixed branch
domain as $s$ ranges over $[t,t+h]$, so $[t,t+h]$ is contained in a
single window of order $n_1-1$ and, by \ref{G1}, $n_1(h)\to\infty$ as
$h\to 0$.

\begin{lemma}\label{lem:images}
There is $C_{\rm im}\geqslant1$ such that for every $s,s'\in[t,t+h]$ and 
$1\leqslant j\leqslant n_1$,
\begin{equation}\label{eq:images}
  C_{\rm im}^{-1}h
  \leqslant
 \frac{\Leb(f_s^j(\bI))}{ |Df_s^{j-1}(c_1(s))|}
  \leqslant C_{\rm im}h,
  \qquad
  C_{\rm im}^{-1}\leqslant\frac{\Leb(f_s^j(\bI))}{\Leb(f_{s'}^j(\bI))}\leqslant C_{\rm im}.
\end{equation}
Moreover, if $j\geqslant n_0$, then
\begin{equation}\label{eq:displacement}
  C_{\rm im}^{-1}\Leb(f_s^j(\bI))\leqslant|c_j(t+h)-c_j(t)|\leqslant C_{\rm im}\Leb(f_s^j(\bI)).
\end{equation}
\end{lemma}

\begin{proof}
The interval $f_s(\bI)$ has $c_1(s)$ as an endpoint and length
$\asymp h$, and by \eqref{eq:noreturn} $f_s^{j-1}$ is a diffeomorphism
on it for $j\leqslant n_1$. The lengths $\Leb(f_s^i(\bI))$, $i\leqslant j$, grow by a
factor at least $\lambda$ at each step and are at most $1$, so
$\sum_{i\leqslant j}\Leb(f_s^i(\bI))\leqslant K$, and bounded distortion gives the first
part of \eqref{eq:images}. For the second part, we compare
$|Df_s^{j-1}(c_1(s))|$ and $|Df_{s'}^{j-1}(c_1(s'))|$. The points
$c_i(s),c_i(s')$ lie in the same branch domain for $i<n_1$, and
$|c_i(s)-c_i(s')|\leqslant hC_J\max_{u\in[t,t+h]}|Df_u^{i-1}(c_1(u))|$ by
\eqref{eq:dcn}. By induction on $j$, using the first part of
\eqref{eq:images}, this is at most $K\Leb(f_s^i(\bI))$, whose sum over $i$
is bounded. Since also $jh\leqslant K$, the logarithms of the two derivatives
differ by a bounded amount. Finally, for $n_0\leqslant j\leqslant n_1$, $c_j$ is
monotone on $[t,t+h]$ with $|\partial_uc_j|\asymp|Df_u^{j-1}(c_1(u))|$
by Lemma~\ref{lem:pardist}(a) and \eqref{eq:transv}, and
\eqref{eq:displacement} follows from \eqref{eq:images}.
\end{proof}

For a real number $a$, we write $a_+=\max\{a,0\}$ and we recall $n_2=n_2(h)$ as in~\eqref{eq:n2}.

\begin{lemma}\label{lem:n1}
There are constants $C_{\rm ret},R>0$ and $h_0>0$, depending only on
the family and on $t$ (not on $h$), such that for every
$h\in(0,h_0)$ and every $s\in[t,t+h]$,
\begin{gather}
  \Leb(f_s^{n_1}(\bI))\geqslant C_{\rm ret}^{-1}|\log h|^{-2},
  \qquad n_1\geqslant R|\log h|,\label{eq:n1a}\\
  (n_2-n_1)_+\leqslant\frac{2}{\log\lambda}\log|\log h|+C_{\rm ret} .\label{eq:n1}
\end{gather}
\end{lemma}

\begin{proof}
Let $s_1\in[t,t+h]$ and $q\in\bI$ with $f_{s_1}^{n_1}(q)\in\bI$. Since
$c,q\in\bI$, both $c_{n_1}(s_1)$ and $f_{s_1}^{n_1}(q)$ lie in
$f_{s_1}^{n_1}(\bI)$, so by \ref{G2} and \eqref{eq:displacement},
\[
  n_1^{-2}\leqslant|c_{n_1}(t)-c|\leqslant|c_{n_1}(t)-c_{n_1}(s_1)|
  +\Leb(f_{s_1}^{n_1}(\bI))+2C_*h\leqslant K\Leb(f_{s_1}^{n_1}(\bI))+2C_*h .
\]
Since $\lambda^{n_1}h\leqslant K\Leb(f_{s_1}^{n_1}(\bI))\leqslant K$, we have $n_1\leqslant
K|\log h|$, so $\Leb(f_{s_1}^{n_1}(\bI))\geqslant K^{-1}|\log h|^{-2}$, and by
\eqref{eq:images} the same holds for every $s\in[t,t+h]$. On the other
hand $\Leb(f_s^{n_1}(\bI))\leqslant Kh\Lambda^{n_1}$, which gives $n_1\geqslant
R|\log h|$ for any $R<1/\log\Lambda$ and $h$ small. Finally, by
\eqref{eq:images}, $h|Df_t^{n_1-1}(c_1(t))|\geqslant K^{-1}|\log h|^{-2}$,
while $h|Df_t^{n_2-1}(c_1(t))|\leqslant K$ by the definition of $n_2$. Since
$|Df_t^{n_2-1}(c_1)|\geqslant\lambda^{n_2-n_1}|Df_t^{n_1-1}(c_1)|$ when
$n_2\geqslant n_1$, we get $\lambda^{(n_2-n_1)_+}\leqslant K|\log h|^2$.
\end{proof}

\begin{remark}
The last bound in \eqref{eq:n1} is of order $\log|\log h|$, not
$\log\log|\log h|$: the polynomial recurrence \eqref{eq:recurrence}
only guarantees that the windows return to $\bI$ at a scale
$|\log h|^{-2}$, and it takes about $\log|\log h|$ further iterates to
expand them to size one. This affects the bound on the transfer
operator in Lemma~\ref{lem:BV} below, which we prove in a form that
avoids any loss.
\end{remark}

\begin{lemma}\label{lem:overlaps}
Let $L_k=f_s^{-k}(\bI)$, $1\leqslant k\leqslant n$, with $s\in\{t,t+h\}$. There is $C_{\rm ov}>0$ and 
$\eta\in(0,1)$ such that, for every bounded $\psi$,
\[
  \Bigl|\int_{\bigcup_kL_k}\psi\,dx-\sum_{k=1}^n\int_{L_k}\psi\,dx\Bigr|
  \leqslant\|\psi\|_\infty\sum_{i\ne j}\Leb(L_{i}\cap L_{j})
  \leqslant C_{\rm ov}\|\psi\|_\infty n^2h^{1+\eta}.
\]
The same holds for any sets $L_k'\subseteq L_k$.
\end{lemma}

\begin{proof}
The first inequality is the Bonferroni inequality
$0\leqslant\sum_k\mathbf 1_{L_k}-\mathbf 1_{\bigcup_kL_k}\leqslant
\sum_{k_1<k_2}\mathbf 1_{L_{k_1}\cap L_{k_2}}$. For $k_1<k_2$ and
$j=k_2-k_1$, $L_{k_1}\cap L_{k_2}=f_s^{-k_1}(\bI\cap f_s^{-j}(\bI))$,
which is empty unless $j\geqslant n_1$. For $j\geqslant n_1$, by duality and
\eqref{eq:gap},
$\Leb(\bI\cap f_s^{-j}(\bI))=\int\mathbf 1_{\bI}\cL_s^j\mathbf 1_{\bI}\leqslant
Kh(h+\theta^j)$, and $\Leb(f_s^{-k_1}(E))\leqslant K\Leb(E)$ for every Borel $E$.
Hence, by Lemma~\ref{lem:n1}, the sum is at most $Kn^2h^2+Knh\theta^{n_1}\leqslant C_{\rm ov}n^2h^{1+\eta}$
with $\eta=\min\{1/2,R|\log\theta|\}$.
\end{proof}

\begin{lemma}\label{lem:orbit} Let $\varphi \in C^{\alpha}$ and
$s\in\{t,t+h\}$. Then, as $h\to0$,
\begin{enumerate}[label=\textup{(\alph*)}]
\item $\sum_{m=1}^{n_2}|\varphi(c_m(t+h))-\varphi(c_m(t))|=O(\log|\log h|)$,
\item $\sum_{m=1}^{n_2}\min\{\Leb(f_s^m(\bI)),1\}^\alpha=O(\log|\log h|)$.
\end{enumerate}
\end{lemma}

\begin{proof}
For $m\leqslant\min\{n_1,n_2\}$, by \eqref{eq:images}, \eqref{eq:displacement}
(or \eqref{eq:dcn} if $m<n_0$) and the definition of $n_2$,
\[
  |c_m(t+h)-c_m(t)|+\Leb(f_s^m(\bI))\leqslant Kh|Df_t^{m-1}(c_1(t))|
  \leqslant Kh|Df_t^{n_2}(c^\pm)|\lambda^{-(n_2-m)}\leqslant K\lambda^{-(n_2-m)} .
\]
Since $\varphi\in C^\alpha$, the corresponding terms in (a) and (b) are
bounded by $K\lambda^{-\alpha(n_2-m)}$, whose sum is bounded. The
remaining indices $\min\{n_1,n_2\}<m\leqslant n_2$ number at most
$(n_2-n_1)_+=O(\log|\log h|)$ by \eqref{eq:n1}, and each term is
bounded.
\end{proof}

\begin{lemma}\label{lem:BV}
Let $A=\lceil 2/|\log\theta|\rceil$ and $n_3=n_3(h)=n_2+\lceil
A\log|\log h|\rceil$. There is $C_{\rm BV}$ such that, for $h$ small,
$s\in\{t,t+h\}$ and every interval $W\subseteq\bI$,
\[
  \|\cL_s^{n_3}(\mathbf 1_W)\|_{BV}\leqslant C_{\rm BV}h .
\]
\end{lemma}

\begin{proof}
Let $n_1'=\min\{n_1,n_2\}$. By \eqref{eq:noreturn}, $c$ divides $W$
into at most two intervals $W^\pm$, each mapped diffeomorphically by
$f_s^{n_1'}$, with bounded distortion (as in the proof of
Lemma~\ref{lem:images}). Hence $\psi:=\cL_s^{n_1'}\mathbf 1_W$ is the sum
of two functions of the form $\mathbf 1_{f_s^{n_1'}(W^\pm)}/
|Df_s^{n_1'}\circ(f_s^{n_1'}|_{W^\pm})^{-1}|$, and
\[
  \|\psi\|_{BV}\leqslant K\sup_{z\in\bI\setminus\{c\}}|Df_s^{n_1'}(z)|^{-1}
  \leqslant\frac{Kh}{\Leb(f_s^{n_1'}(\bI))}\leqslant Kh|\log h|^2,
\]
by \eqref{eq:images} and \eqref{eq:n1a} if $n_1'=n_1$, and by the
definition of $n_2$ (and \eqref{eq:images}) if $n_1'=n_2$. Moreover
$\int\psi=\Leb(W)\leqslant2C_*h$. By \eqref{eq:gap}, for $k=n_3-n_1'\geqslant
A\log|\log h|$,
\[
  \|\cL_s^k\psi\|_{BV}\leqslant\|\rho_s\|_{BV}\int\psi+C_{\rm SG}\theta^k\|\psi\|_{BV}
  \leqslant Kh+C_{\rm SG}|\log h|^{-2}\cdot Kh|\log h|^2=O(h).\qedhere
\]
\end{proof}

\section{The expansion}\label{sec:expansion}
The main result of this section is Proposition~\ref{prop:expansion}, which makes the heuristic formula~\eqref{eq:heuristic} rigorous: at a good parameter, $\Gamma(t+h)-\Gamma(t)$ equals $h\,\rho_*(h)\,\fD_t\,J_t(c)$ times the Birkhoff sum $S_{n_2(h)}(t)$ along the postcritical orbit, up to an error $O(h\log|\log h|)$, which is negligible at the scale $\omega(h)$.

\begin{proposition}\label{prop:expansion}
Let $t$ be a good parameter, $h>0$ small, and let
\[
  \rho_*(h)=\begin{cases}\rho_{t+h}(c)&\text{if }J_t(c)>0,\\
  \rho_t(c)&\text{if }J_t(c)<0.\end{cases}
\]
Then
\begin{enumerate}
\item[\rm{(i)}] $\rho_*(h)\to\rho_t(c)$ as $h\to 0$, and
\item[\rm{(ii)}] 
  $\Gamma(t+h)-\Gamma(t)=h\,\rho_*(h)\,\fD_t\,J_t(c)\,S_{n_2(h)}(t)
  +O\bigl(h\log|\log h|\bigr)$.
\end{enumerate}
\end{proposition}

Throughout the proof, $t$ is fixed, $\int\varphi\,d\mu_t=0$, $n=n(h)$,
$n_2=n_2(h)$ and $n_3=n_3(h)$ are as in Section~\ref{sec:shadow},
\eqref{eq:n2} and Lemma~\ref{lem:BV}, and $K$ denotes a constant
independent of $h$ and $m$. Put $\bar\rho=\sup_s\|\rho_s\|_{BV}<\infty$
(see \eqref{eq:gap}). In particular, $0\leqslant\rho_s(z)\leqslant\bar\rho$ for
all $s$ and $z$. By \eqref{eq:Jtail}, $|\cJ_m(c)|\leqslant C_J$ for every
$m\geqslant0$, so
\begin{equation}\label{eq:LebK}
  \Leb(K_m)=\Leb(\tilde K_m)=h\,|\cJ_m(c)|\,\fD_t\leqslant C_J\fD_t\,h .
\end{equation}

\begin{cl}[a priori bound]\label{cl:apriori}
$|\Gamma(t+h)-\Gamma(t)|=O(h|\log h|)$. In particular
\begin{equation}\label{eq:apriori}
  \int\varphi\,d\mu_{t+h}=O(h|\log h|).
\end{equation}
\end{cl}

\begin{proof}
In \eqref{eq:decomposition}, the first term is $O(h)$ by
Proposition~\ref{prop:shadowable}, the two integrals over the
complements of $A_{h,n}$ and $B_{h,n}$ are at most
$\|\varphi\|_\infty\,O(nh)$ by Lemma~\ref{lem:complement}, and
$h^2n^2=O(h)$. Since $n=O(|\log h|)$, this gives the first assertion.
The second follows from $\Gamma(s)-\int\varphi\,d\mu_s$ being
independent of $s$ (we replaced $\varphi$ by $\hat\varphi_t$) and
$\int\varphi\,d\mu_t=0$.
\end{proof}

For $0\leqslant m\leqslant n$ let
\[
  (\varepsilon_m,\,s_m,\,K_m')=\begin{cases}(+1,\,t+h,\,K_m)&\text{if }\cJ_m(c)\leqslant0,\\
  (-1,\,t,\,\tilde K_m)&\text{if }\cJ_m(c)>0,\end{cases}
\]
and define the \emph{window terms}
\[
  T_m=\int_{f_{s_m}^{-(n-m)}K_m'}\varphi(f_{s_m}^n(x))\,dx
  =\int_{K_m'}\varphi(f_{s_m}^m(z))\,\cL_{s_m}^{n-m}1(z)\,dz,
  \qquad
  W_m=\int_{K_m'}\varphi(f_{s_m}^m(z))\,dz ,
\]
where the equality is \eqref{eq:duality} with $\ell=0$,
$F=\mathbf 1_{K_m'}\cdot\varphi\circ f_{s_m}^m$ and $G=1$. Note that
$K_m'\subseteq\bI$ is an interval containing $c$, and that
$\varepsilon_m|\cJ_m(c)|=-\cJ_m(c)$ for every $m$.

\begin{cl}[reduction to window terms]\label{cl:windows}
\[
  \Gamma(t+h)-\Gamma(t)=\sum_{m=0}^n\varepsilon_mT_m+O(h).
\]
\end{cl}

\begin{proof}
By \eqref{eq:decomposition}, Proposition~\ref{prop:shadowable} and
$h^2n^2=O(h)$,
\[
  \Gamma(t+h)-\Gamma(t)=\int_{[0,1]\setminus A_{h,n}}\varphi(f_{t+h}^n(x))\,dx
  -\int_{[0,1]\setminus B_{h,n}}\varphi(f_t^n(y))\,dy+O(h).
\]
By Lemma~\ref{lem:complement}(a), $[0,1]\setminus A_{h,n}$ coincides,
up to a set of measure $O(nh^{1+\gamma})=O(h)$, with
$\bigcup_{k=0}^nf_{t+h}^{-k}(I_{n-k})\cup E_{h,n}$, and
$\Leb(E_{h,n})\leqslant2C_{\rm ch}h$ by Lemma~\ref{lem:E}. Since $\varphi$ is
bounded, we may therefore integrate over
$\bigcup_kf_{t+h}^{-k}(I_{n-k})$ at a cost $O(h)$. Since
$I_{n-k}\subseteq\bI$, these sets are contained in the sets
$L_k=f_{t+h}^{-k}(\bI)$ of Lemma~\ref{lem:overlaps}, together with
$L_0=\bI$ for $k=0$. (The proof of Lemma~\ref{lem:overlaps} covers
$k_1=0$ verbatim: $\bI\cap f_{t+h}^{-j}(\bI)=\emptyset$ for $j<n_1$, and
$\Leb(\bI\cap f_{t+h}^{-j}(\bI))\leqslant Kh(h+\theta^j)$ for $j\geqslant n_1$.)
By that lemma we may replace the integral over the union by the sum of
the integrals, at a cost $O(n^2h^{1+\eta})=O(h)$. Writing $m=n-k$ and
discarding the empty sets $I_m$, we obtain
\[
  \int_{[0,1]\setminus A_{h,n}}\varphi(f_{t+h}^n(x))\,dx
  =\sum_{m:\ \cJ_m(c)\leqslant0}T_m+O(h).
\]
In the same way, Lemma~\ref{lem:complement}(b), Lemma~\ref{lem:E} and
Lemma~\ref{lem:overlaps} with $s=t$ give
\[
  \int_{[0,1]\setminus B_{h,n}}\varphi(f_t^n(y))\,dy
  =\sum_{m:\ \cJ_m(c)\geqslant0}\int_{f_t^{-(n-m)}\tilde K_m}\varphi(f_t^n(y))\,dy+O(h).
\]
If $\cJ_m(c)=0$ (for instance $m=0$), then $K_m=\tilde K_m=\{c\}$ and the
corresponding terms vanish in both sums, so the second sum equals
$\sum_{m:\ \cJ_m(c)>0}T_m$. Subtracting the two identities proves the
claim.
\end{proof}

\begin{cl}[freezing the density]\label{cl:density}
For $0\leqslant m\leqslant n$,
\[
  \bigl|T_m-\rho_{s_m}(c)\,W_m\bigr|\leqslant Kh\bigl(\theta^{n-m}+h^\beta\bigr),
\]
with $\beta>0$ as in Lemma~\ref{lem:density}. Consequently
$\sum_{m=0}^n\bigl|T_m-\rho_{s_m}(c)W_m\bigr|=O(h)$.
\end{cl}

\begin{proof}
By \eqref{eq:gap} with $\psi=1$ and $\|\cdot\|_\infty\leqslant\|\cdot\|_{BV}$,
$|\cL_{s_m}^{n-m}1-\rho_{s_m}|\leqslant C_{\rm SG}\theta^{n-m}\|1\|_{BV}$, and by
Lemma~\ref{lem:density}, $|\rho_{s_m}(z)-\rho_{s_m}(c)|\leqslant Kh^\beta$ for
$z\in\bI\supseteq K_m'$. Hence
\[
  \bigl|T_m-\rho_{s_m}(c)W_m\bigr|
  \leqslant\|\varphi\|_\infty\Leb(K_m')\,\sup_{z\in K_m'}\bigl|\cL_{s_m}^{n-m}1(z)-\rho_{s_m}(c)\bigr|
  \leqslant Kh\bigl(\theta^{n-m}+h^\beta\bigr)
\]
by \eqref{eq:LebK}. Summing over $m\leqslant n$ gives
$O(h)+O(nh^{1+\beta})=O(h)$.
\end{proof}

\begin{cl}[truncation at $n_2$]\label{cl:truncation}
For $h$ small, it holds $n_2<n_3<n$, and
\begin{enumerate}
\item[\rm{(a)}] $|W_m|\leqslant Kh$ for every $0\leqslant m\leqslant n$,
\item[\rm{(b)}] $|W_m|\leqslant Kh^2|\log h|+K\theta^{m-n_3}h$ for $n_3<m\leqslant n$.
\end{enumerate}
Consequently $\sum_{n_2<m\leqslant n}|W_m|=O(h\log|\log h|)$.
\end{cl}

\begin{proof}
By Lemma~\ref{lem:n2}(b), $n_3\leqslant|\log h|/\log\lambda+A\log|\log h|+3$,
while $n\geqslant K_0(|\log h|-1)\geqslant2|\log h|/\log\lambda-K_0$. Hence
$n_3<n$ for $h$ small. (a) follows from $|W_m|\leqslant\|\varphi\|_\infty
\Leb(K_m')$ and \eqref{eq:LebK}. For (b), put $g_m=\cL_{s_m}^{n_3}
\mathbf 1_{K_m'}$. By \eqref{eq:duality},
\[
  W_m=\int\varphi\,\cL_{s_m}^m\mathbf 1_{K_m'}\,dz
  =\int\varphi\,\cL_{s_m}^{m-n_3}g_m\,dz .
\]
By Lemma~\ref{lem:BV}, $\|g_m\|_{BV}\leqslant C_{\rm BV}h$, and $\int
g_m=\Leb(K_m')$. By \eqref{eq:gap},
\[
  |W_m|\leqslant\Bigl|\int\varphi\,d\mu_{s_m}\Bigr|\Leb(K_m')
  +C_{\rm SG}C_{\rm BV}\|\varphi\|_\infty\,\theta^{m-n_3}h .
\]
The integral $\int\varphi\,d\mu_{s_m}$ vanishes if $s_m=t$ and is
$O(h|\log h|)$ by \eqref{eq:apriori} if $s_m=t+h$. Together with
\eqref{eq:LebK}, this gives (b). Summing (b) over $n_3<m\leqslant n$ gives
$O(nh^2|\log h|)+O(h)=O(h)$, and summing (a) over the
$n_3-n_2\leqslant A\log|\log h|+1$ indices $n_2<m\leqslant n_3$ gives
$O(h\log|\log h|)$.
\end{proof}

\begin{cl}[freezing the observable]\label{cl:observable}
For $0\leqslant m\leqslant n_2$,
\[
  \bigl|W_m-\Leb(K_m')\,\varphi(c_m(t))\bigr|
  \leqslant Kh\Bigl(\min\{\Leb(f_{s_m}^m(\bI)),1\}^\alpha
  +|\varphi(c_m(t+h))-\varphi(c_m(t))|\Bigr).
\]
Consequently
$\sum_{m=0}^{n_2}\bigl|W_m-\Leb(K_m')\varphi(c_m(t))\bigr|=O(h\log|\log h|)$.
\end{cl}

\begin{proof}
Let $z\in K_m'\subseteq\bI$. Since $c\in\bI$, both $f_{s_m}^m(z)$ and
$c_m(s_m)=f_{s_m}^m(c)$ lie in the interval $f_{s_m}^m(\bI)\subseteq[0,1]$,
so their distance is at most $\min\{\Leb(f_{s_m}^m(\bI)),1\}$ and
\[
  |\varphi(f_{s_m}^mz)-\varphi(c_m(s_m))|
  \leqslant|\varphi|_\alpha\min\{\Leb(f_{s_m}^m(\bI)),1\}^\alpha .
\]
Moreover $|\varphi(c_m(s_m))-\varphi(c_m(t))|$ is $0$ if $s_m=t$, and is
at most $|\varphi(c_m(t+h))-\varphi(c_m(t))|$ in any case. Integrating
over $K_m'$ and using \eqref{eq:LebK} gives the first assertion. For the
sum, the term $m=0$ is $O(h^{1+\alpha})$. For $1\leqslant m\leqslant n_2$, since
$s_m$ depends on $m$, we bound
$\min\{\Leb(f_{s_m}^m(\bI)),1\}^\alpha$ by the sum of the same quantities
for $s=t$ and $s=t+h$, and apply Lemma~\ref{lem:orbit}(b) to each.
The second terms are summed by Lemma~\ref{lem:orbit}(a).
\end{proof}

\begin{cl}[stabilization of the sign]\label{cl:sign}
There is $m_*\geqslant1$, independent of $h$, such that
$\sgn\cJ_m(c)=-\sgn J_t(c)$ and $\rho_{s_m}(c)=\rho_*(h)$ for every
$m\geqslant m_*$.
\end{cl}

\begin{proof}
Since $\cJ_m(c)=-J_t^{(m)}(c)$, \eqref{eq:Jtail} gives
$|\cJ_m(c)+J_t(c)|\leqslant C_{\rm tail}\lambda^{-m}$. As $t$ is good,
$J_t(c)\ne0$. Let $m_*\geqslant1$ be such that $C_{\rm tail}\lambda^{-m_*}<|J_t(c)|$.
For $m\geqslant m_*$, $\cJ_m(c)$ has the sign of $-J_t(c)$. If $J_t(c)>0$,
then $\cJ_m(c)<0$, so $s_m=t+h$ and $\rho_{s_m}(c)=\rho_{t+h}(c)=\rho_*(h)$.
If $J_t(c)<0$, then $\cJ_m(c)>0$, so $s_m=t$ and
$\rho_{s_m}(c)=\rho_t(c)=\rho_*(h)$.
\end{proof}

We are now ready to prove Proposition~\ref{prop:expansion}.

\begin{proof}[Proof of Proposition~\ref{prop:expansion}]
For (i), if $J_t(c)<0$, then $\rho_*(h)=\rho_t(c)$, and if $J_t(c)>0$, then
$\rho_*(h)=\rho_{t+h}(c)\to\rho_t(c)$ by Lemma~\ref{lem:density}. For (ii), by Claims~\ref{cl:windows} and~\ref{cl:density} and
$0\leqslant\rho_{s_m}(c)\leqslant\bar\rho$,
\[
  \Gamma(t+h)-\Gamma(t)=\sum_{m=0}^n\varepsilon_m\rho_{s_m}(c)\,W_m+O(h).
\]
By Claim~\ref{cl:truncation}, the terms $n_2<m\leqslant n$ contribute
$O(h\log|\log h|)$, and by Claim~\ref{cl:observable} we may replace
$W_m$ by $\Leb(K_m')\varphi(c_m(t))$ for $m\leqslant n_2$ at the same cost.
Since $\Leb(K_m')=h|\cJ_m(c)|\fD_t$ and $\varepsilon_m|\cJ_m(c)|=-\cJ_m(c)$,
\begin{equation}\label{eq:expansion-sum}
  \Gamma(t+h)-\Gamma(t)=h\fD_t\sum_{m=0}^{n_2}\rho_{s_m}(c)
  \bigl(-\cJ_m(c)\bigr)\varphi(c_m(t))+O(h\log|\log h|).
\end{equation}
Let $m_*$ be as in Claim~\ref{cl:sign}. The terms $m<m_*$ in
\eqref{eq:expansion-sum} are at most $h\fD_t\bar\rho\,C_J\|\varphi\|_\infty$
each, so they contribute $O(h)$. For $m_*\leqslant m\leqslant n_2$ we have
$\rho_{s_m}(c)=\rho_*(h)$, and we write $-\cJ_m(c)=J_t(c)-(\cJ_m(c)+J_t(c))$.
Since $\sum_{m\geqslant0}|\cJ_m(c)+J_t(c)|\,|\varphi(c_m(t))|\leqslant
C_{\rm tail}\|\varphi\|_\infty\sum_m\lambda^{-m}=O(1)$, and since
$S_{n_2}(t)-\sum_{m_*\leqslant m\leqslant n_2}\varphi(c_m(t))
=\sum_{1\leqslant m<m_*}\varphi(c_m(t))=O(1)$,
\[
  \sum_{m=m_*}^{n_2}\rho_*(h)\bigl(-\cJ_m(c)\bigr)\varphi(c_m(t))
  =\rho_*(h)\,J_t(c)\,S_{n_2}(t)+O(1).
\]
Multiplying by $h\fD_t$ and inserting in \eqref{eq:expansion-sum} gives (ii).
\end{proof}

\begin{remark}
In (ii) the main term is typically of order
$h\sqrt{|\log h|}$ and at most of order $\omega(h)$, while the error is
$O(h\log|\log h|)$. This precision is what makes the functional
statement of Theorem~\ref{thm:B} possible. Note also that we never
replace $\rho_{t+h}(c)$ by $\rho_t(c)$ inside the sum. This is why only
the continuity of $s\to\rho_s(c)$ at $t$, and no rate, is needed.
\end{remark}

\section{Proofs of the main results}\label{sec:proofs}
We combine the expansion of Proposition~\ref{prop:expansion} with the law of the iterated logarithm and Strassen's functional law along the postcritical orbit, conditions \ref{G4} and \ref{G5}, to prove Theorems~\ref{thm:A} and~\ref{thm:B} and their corollaries.

By Proposition~\ref{prop:good}, it suffices to prove
Theorems~\ref{thm:A} and~\ref{thm:B} at a good parameter $t$. Write
$\tau=|\log h|$ and recall that $\int\varphi\,d\mu_t=0$, so that
$S_N(t)=\sum_{m\leqslant N}\varphi(c_m(t))$. By Lemma~\ref{lem:positive},
\[
  \Psi_t=\sigma_t(\varphi)\,\rho_t(c)\,\fD_t\,J_t(c)\,\chi_t^{-1/2}.
\]

\begin{proof}[Proof of Theorem~\ref{thm:A}]
By Proposition~\ref{prop:expansion},
\[
  \frac{\Gamma(t+h)-\Gamma(t)}{\omega(h)}
  =\rho_*(h)\,\fD_t\,\frac{J_t(c)S_{n_2}(t)}{\sqrt{2n_2\log\log n_2}}
  \cdot\sqrt{\frac{2n_2\log\log n_2}{\tau\log\log\tau}}
  +O\Bigl(\frac{\log\tau}{\sqrt{\tau\log\log\tau}}\Bigr),
\]
with $n_2=n_2(h)$. As $h\downarrow0$, the square root converges to
$\sqrt{2/\chi_t}$ by Lemma~\ref{lem:n2}(c), $\rho_*(h)\to\rho_t(c)>0$
by Proposition~\ref{prop:expansion} and Lemma~\ref{lem:positive}, and
the error tends to zero. By \ref{G4}, applied according to the sign of
$J_t(c)$,
\[
  \limsup_{N\to\infty}\frac{J_t(c)S_N(t)}{\sqrt{2N\log\log N}}
  =|J_t(c)|\sigma_t(\varphi),\qquad
  \liminf_{N\to\infty}\frac{J_t(c)S_N(t)}{\sqrt{2N\log\log N}}
  =-|J_t(c)|\sigma_t(\varphi).
\]
Since $n_2(h)$ takes every sufficiently large integer value as
$h\downarrow0$ (Lemma~\ref{lem:n2}(a)), the $\limsup$ and $\liminf$ over
$h\downarrow0$ of the second factor coincide with those over
$N\to\infty$. Since the other factors converge to positive limits, we
obtain \eqref{eq:thmA}. The constant is positive by
Lemma~\ref{lem:positive}.

For the left increments, consider the reversed family $g_s=f_{-s}$,
$s\in[-b,-a]$. It satisfies \ref{H1}--\ref{H4}, its SRB measures,
densities, diffusion coefficients and Lyapunov exponents are those of
$f_{-s}$, and its transversality coefficient is $-J_{-s}(c)$. Applying
the first part to $g$ at the parameter $-t$ gives the claim for
$h\to\Gamma(t-h)-\Gamma(t)$.
\end{proof}

\begin{proof}[Proof of Theorem~\ref{thm:B}]
Fix $\delta\in(0,1)$. Let $T=T(h)=n_2(h)$ and, for $u\in[\delta,1]$,
$\vartheta_h(u)=n_2(h^u)/T\in[0,1]$ (note that $n_2(h^u)\leqslant n_2(h)$).
Let $\zeta^t_N$ be as in \ref{G5}. Since $T\vartheta_h(u)$ is an integer, it holds
\[
  \zeta^t_T(\vartheta_h(u))=\frac{S_{n_2(h^u)}(t)}{\sigma_t(\varphi)
  \sqrt{2T\log\log T}} .
\]

By Lemma~\ref{lem:n2}(c),
$n_2(h')=|\log h'|/\chi_t+o(|\log h'|)$ as $h'\downarrow0$. Since
$|\log h^u|=u\tau\geqslant\delta\tau$, the error is $o(\tau)$ uniformly in
$u\in[\delta,1]$, so
$\sup_{u\in[\delta,1]}|\vartheta_h(u)-u|\to0$ and $T\chi_t/\tau\to1$.

Applying Proposition~\ref{prop:expansion} at the scale
$h^u$ and dividing by $h^u\Psi_t\sqrt{2\tau\log\log\tau}$, we get
\[
  X^t_h(u)=\frac{\rho_*(h^u)}{\rho_t(c)}\cdot
  \sqrt{\frac{\chi_tT\log\log T}{\tau\log\log\tau}}\cdot
  \zeta^t_T(\vartheta_h(u))
  +O\Bigl(\frac{\log\tau}{\sqrt{\tau}}\Bigr),
\]
uniformly in $u\in[\delta,1]$. Since $h^u\leqslant h^\delta\to0$, the first
factor tends to $1$ uniformly in $u$, and so does the second. By \ref{G5}, $\{\zeta^t_N\}$ is relatively compact in
$C[0,1]$, hence uniformly bounded and equicontinuous. Therefore
$\sup_{u\in[\delta,1]}|\zeta^t_T(\vartheta_h(u))-\zeta^t_T(u)|\to0$, and
\[
  \sup_{u\in[\delta,1]}\bigl|X^t_h(u)-\zeta^t_{T(h)}(u)\bigr|\longrightarrow0
  \quad
    \mbox{when}
    \quad  h\downarrow0.
\]
As $h\downarrow0$, $T(h)\to\infty$ and takes every sufficiently large
integer value (Lemma~\ref{lem:n2}(a)). Hence, if $h_j\downarrow0$, a
subsequence of $\zeta^t_{T(h_j)}$ converges to some $g\in\cK$ by
\ref{G5}, and then $X^t_{h_j}|_{[\delta,1]}\to g|_{[\delta,1]}$ along it.
Conversely, if $\zeta^t_{N_j}\to g$, choosing $h_j\downarrow0$ with
$T(h_j)=N_j$ gives $X^t_{h_j}|_{[\delta,1]}\to g|_{[\delta,1]}$. This
proves Theorem~\ref{thm:B}.
\end{proof}

\begin{proof}[Proof of Corollary~\ref{cor:C}]
Since $X^t_h(1)=(\Gamma(t+h)-\Gamma(t))/(\sqrt2\,\Psi_t\,\omega(h))$, this
follows from Theorem~\ref{thm:B} with $u=1$, the symmetry of $\cK$, and
$\{g(1):g\in\cK\}=[-1,1]$ (by Cauchy--Schwarz $|g(1)|\leqslant1$, and
$g(u)=xu$ with $|x|\leqslant1$ attains every value).
\end{proof}

\begin{proof}[Proof of Corollary~\ref{cor:tent}]
The tent family satisfies \ref{H1}, \ref{H2} with $\lambda=a>\sqrt2$, and
\ref{H4} since $c_1(t)=t/2<1$. For $t>\sqrt2$ the tent map is locally
eventually onto, hence mixing, on its dynamical interval \cite{BDOT91}, so
\ref{H3} holds. Here $\fD_t=2/t$, $\chi_t=\log t$, and
$v_t(x)=\min\{x,1-x\}=f_t(x)/t$, which gives the formula for $J_t(1/2)$.
By \cite[Section~7.1]{Sch11}, the ratio $|\partial_tc_n(t)|/
|Df_t^{n-1}(c_1(t))|$ is bounded away from zero uniformly in $t\in
[a,b]$ and $n$ large, so $J_t(1/2)\ne0$ whenever $1/2$ is not periodic, i.e., for almost every $t$ (Lemma~\ref{lem:transv}(b)). Now apply Theorem~\ref{thm:A}.
\end{proof}

\begin{remark}\label{rem:strong}
Combining Proposition~\ref{prop:expansion}(ii) with the almost sure invariance
principle of \cite{Sch15} shows that, at the scale $h$, the increment
$(\Gamma(t+h)-\Gamma(t))/(h\rho_*(h)\fD_tJ_t(c)\sigma_t(\varphi))$ behaves
like a Brownian motion evaluated at the \emph{random} time $n_2(h)$.
Replacing $n_2(h)$ by the deterministic time $|\log h|/\chi_t$ would
require a rate in Lemma~\ref{lem:n2}(c), i.e., a law of the iterated
logarithm (or a central limit theorem with a rate) for the Birkhoff
sums of $\log|Df_t|$ along the postcritical orbit. Since $\log|Df_t|$
is discontinuous at $c$, this is not covered by \cite{Sch15}, and it is not
needed for Theorems~\ref{thm:A} and~\ref{thm:B}.
\end{remark}


\subsection*{Acknowledgements}
S.~A.~P\'erez thanks the Pontif\'icia Universidade Cat\'olica do Rio de Janeiro
(PUC-Rio), Brazil, for its hospitality. Both authors thank the Universidad Técnica Federico Santa María  
for its hospitality.
\section*{Statements and Declarations}

\noindent\textbf{Funding.}
Sebasti\'an A.~P\'erez was partially supported by the Fondo Nacional de
Desarrollo Cient\'ifico y Tecnol\'ogico (FONDECYT) of the Agencia Nacional de
Investigaci\'on y Desarrollo (ANID), Chile, through grant FONDECYT Regular
No.~1250697.

\smallskip\noindent\textbf{Competing interests.}
The authors have no competing interests to declare that are relevant to the
content of this article.

\smallskip\noindent\textbf{Data availability.}
Data sharing is not applicable to this article, as no datasets were generated
or analysed during the current study.

\smallskip\noindent\textbf{Use of AI tools.}
During the preparation of this manuscript, the authors used Claude (Anthropic)
for language editing, \LaTeX{} formatting, and suggestions to improve the
exposition of some proofs. All suggestions were reviewed and verified by the
authors, who take full responsibility for the content of this paper.

\end{document}